\documentclass[12pt]{amsart}

\usepackage[margin=1.25in]{geometry}

\usepackage{amsmath}
\usepackage{amsthm}
\usepackage{amssymb}
\usepackage{caption}
\usepackage[curve]{xypic}
\usepackage{cite}
\usepackage{enumitem}
\usepackage{url}
\usepackage{color}
\usepackage[usenames,dvipsnames]{xcolor}
\usepackage{graphicx}
\usepackage{tikz}
\tikzset{
    holeloop/.style={black, thick},
    slitloop/.style={black, thick}
}
\usepackage{tikz-cd}
\usepackage{hyperref} 
\usepackage{verbatim}
\usepackage{multirow}
\usepackage{subcaption}
\usepackage{graphicx}
\usepackage{algorithm}
\usepackage{algorithmic}
\usetikzlibrary{decorations.markings,shapes.geometric}
\usetikzlibrary{decorations.pathreplacing}
 \usetikzlibrary{calc,decorations.markings,decorations.pathreplacing}

\setlist{itemsep=4pt, topsep=4pt}

\makeatletter

\def\chaptermark#1{}%whatever

\def\chapter{%
\if@openright\cleardoublepage\else\clearpage\fi
\thispagestyle{plain}\global\@topnum\z@
\@afterindenttrue \secdef\@chapter\@schapter}

\def\@chapter[#1]#2{\refstepcounter{chapter}%
\ifnum\c@secnumdepth<\z@ \let\@secnumber\@empty
\else \let\@secnumber\thechapter \fi
\typeout{\chaptername\space\@secnumber}%
\def\@toclevel{0}%
\ifx\chaptername\appendixname \@tocwriteb\tocappendix{chapter}{#2}%
\else \@tocwriteb\tocchapter{chapter}{#2}\fi
\chaptermark{#1}%
\addtocontents{lof}{\protect\addvspace{10\p@}}%
\addtocontents{lot}{\protect\addvspace{10\p@}}%
\@makechapterhead{#2}\@afterheading}
\def\@schapter#1{\typeout{#1}%
\let\@secnumber\@empty
\def\@toclevel{0}%
\ifx\chaptername\appendixname \@tocwriteb\tocappendix{chapter}{#1}%
\else \@tocwriteb\tocchapter{chapter}{#1}\fi
\chaptermark{#1}%
\addtocontents{lof}{\protect\addvspace{10\p@}}%
\addtocontents{lot}{\protect\addvspace{10\p@}}%
\@makeschapterhead{#1}\@afterheading}
\newcommand\chaptername{Chapter}

\def\@makechapterhead#1{\global\topskip 7.5pc\relax
\begingroup
\fontsize{\@xivpt}{18}\bfseries\centering
\ifnum\c@secnumdepth>\m@ne
  \leavevmode \hskip-\leftskip
  \rlap{\vbox to\z@{\vss
      \centerline{\normalsize\mdseries
          \uppercase\@xp{\chaptername}\enspace\thechapter}
      \vskip 3pc}}\hskip\leftskip\fi
 #1\par \endgroup
\skip@34\p@ \advance\skip@-\normalbaselineskip
\vskip\skip@ }
\def\@makeschapterhead#1{\global\topskip 7.5pc\relax
\begingroup
\fontsize{\@xivpt}{18}\bfseries\centering
#1\par \endgroup
\skip@34\p@ \advance\skip@-\normalbaselineskip
\vskip\skip@ }

\newcounter{chapter}

\newif\if@openright

\makeatother

\makeatletter % makes "@" a normal character so that it can be used in macros
\def\@cite#1#2{{\m@th\upshape\bfseries%
[{#1\if@tempswa{\m@th\upshape\mdseries, #2}\fi}]}}
\makeatother % returns "@" to its normal state

\theoremstyle{plain}
\newtheorem{thm}{Theorem}[section]% subsection
\newtheorem{prop}[thm]{Proposition}
\newtheorem{lem}[thm]{Lemma}
\newtheorem{sublem}[thm]{Sublemma}
\theoremstyle{definition}

\newtheorem{ex}[thm]{Example}

\theoremstyle{remark}

\numberwithin{equation}{subsection}
\newcommand{\nc}{\newcommand}
\newcommand{\rnc}{\renewcommand}
\nc\bA{\mathbb{A}}
\nc\bB{\mathbb{B}}
\nc\bC{\mathbb{C}}
\nc\bD{\mathbb{D}}
\nc\bE{\mathbb{E}}
\nc\bF{\mathbb{F}}
\nc\bG{\mathbb{G}}
\nc\bH{\mathbb{H}}
\nc\bI{\mathbb{I}}
\nc{\bJ}{\mathbb{J}} 
\nc\bK{\mathbb{K}}
\nc\bL{\mathbb{L}}
\nc\bM{\mathbb{M}}
\nc\bN{\mathbb{N}}
\nc\bO{\mathbb{O}}
\nc\bP{\mathbb{P}}
\nc\bQ{\mathbb{Q}}
\nc\bR{\mathbb{R}}
\nc\bS{\mathbb{S}}
\nc\bT{\mathbb{T}}
\nc\bU{\mathbb{U}}
\nc\bV{\mathbb{V}}
\nc\bW{\mathbb{W}}
\nc\bY{\mathbb{Y}}
\nc\bX{\mathbb{X}}
\nc\bZ{\mathbb{Z}}
\nc\cA{\mathcal{A}}
\nc\cB{\mathcal{B}}
\nc\cC{\mathcal{C}}
\rnc\cD{\mathcal{D}}
\nc\cE{\mathcal{E}}
\nc\cF{\mathcal{F}}
\nc\cG{\mathcal{G}}
\rnc\cH{\mathcal{H}}
\nc\cI{\mathcal{I}}
\nc{\cJ}{\mathcal{J}} 
\nc\cK{\mathcal{K}}
\rnc\cL{\mathcal{L}}
\nc\cM{\mathcal{M}}
\nc\cN{\mathcal{N}}
\nc\cO{\mathcal{O}}
\nc\cP{\mathcal{P}}
\nc\cQ{\mathcal{Q}}
\rnc\cR{\mathcal{R}}
\nc\cS{\mathcal{S}}
\nc\cT{\mathcal{T}}
\nc\cU{\mathcal{U}}
\nc\cV{\mathcal{V}}
\nc\cW{\mathcal{W}}
\nc\cY{\mathcal{Y}}
\nc\cX{\mathcal{X}}
\nc\cZ{\mathcal{Z}}
\nc\bfA{\mathbf{A}}
\nc\bfB{\mathbf{B}}
\nc\bfC{\mathbf{C}}
\nc\bfD{\mathbf{D}}
\nc\bfE{\mathbf{E}}
\nc\bfF{\mathbf{F}}
\nc\bfG{\mathbf{G}}
\nc\bfH{\mathbf{H}}
\nc\bfI{\mathbf{I}}
\nc{\bfJ}{\mathbf{J}} 
\nc\bfK{\mathbf{K}}
\nc\bfL{\mathbf{L}}
\nc\bfM{\mathbf{M}}
\nc\bfN{\mathbf{N}}
\nc\bfO{\mathbf{O}}
\nc\bfP{\mathbf{P}}
\nc\bfQ{\mathbf{Q}}
\nc\bfR{\mathbf{R}}
\nc\bfS{\mathbf{S}}
\nc\bfT{\mathbf{T}}
\nc\bfU{\mathbf{U}}
\nc\bfV{\mathbf{V}}
\nc\bfW{\mathbf{W}}
\nc\bfY{\mathbf{Y}}
\nc\bfX{\mathbf{X}}
\nc\bfZ{\mathbf{Z}}

\nc{\dmo}{\DeclareMathOperator}
\nc{\wt}{\widetilde}
\rnc{\Re}{\operatorname{Re}}
\rnc{\Im}{\operatorname{Im}}
\rnc{\span}{\operatorname{span}}
\dmo{\rank}{rank}
\dmo{\End}{End}
\dmo{\Hom}{Hom}
\dmo{\Jac}{Jac}
\dmo{\Id}{Id}
\dmo{\Ann}{Ann}
\dmo{\Area}{Area}
\dmo{\CP}{\bC P^1}
\dmo{\rk}{rk}
\dmo{\rel}{rel}
\dmo{\ra}{\rightarrow}
\dmo{\AGL}{\mathrm{AGL}}
\dmo{\AO}{\mathrm{AO}}
\dmo{\Sym}{\mathrm{Sym}}
\dmo{\Hur}{\mathrm{Hur}}
\dmo{\Aut}{\mathrm{Aut}}
\dmo{\Mod}{\mathrm{Mod}}

\rnc{\Col}{\operatorname{Col}}

\nc{\ColOne}{\Col_{\bfC_1}}
\nc{\ColOneX}{\ColOne(X,\omega)}

\nc{\ColTwo}{\Col_{\bfC_2}}
\nc{\ColTwoX}{\ColTwo(X,\omega)}

\nc{\ColThree}{\Col_{\bfC_3}}
\nc{\ColThreeX}{\ColThree(X,\omega)}

\nc{\ColOneTwo}{\Col_{\bfC_1, \bfC_2}}
\nc{\ColOneTwoX}{\ColOneTwo(X,\omega)}

\nc{\ColOneThree}{\Col_{\bfC_1, \bfC_3}}
\nc{\ColOneThreeX}{\ColOneThree(X,\omega)}

\nc{\MOne}{\cM_{\bfC_1}}
\nc{\MTwo}{\cM_{\bfC_2}}
\nc{\MOneTwo}{\cM_{\bfC_1, \bfC_2}}

\nc{\MThree}{\cM_{\bfC_3}}

\nc{\MOneThree}{\cM_{\bfC_1, \bfC_3}}

\dmo{\For}{\cF}

\nc{\GL}{\mathrm{GL}^+(2, \bR)}

\newcommand{\markededge}[4]{%
  \draw[
    decoration={markings,
      mark=at position .62 with {%
        \ifnum#4=1
          \arrow{Stealth[length=3pt,width=3pt]}
        \fi
      },
      mark=at position .30 with {%
        \ifnum#3>0
          \foreach \k in {1,...,#3}{%
            \draw[line width=.5pt]
              ({(\k-(#3+1)/2)*1.9pt},-2pt)
              -- ({(\k-(#3+1)/2)*1.9pt},2pt);
          }%
        \fi
      }
    },
    postaction={decorate}
  ] (#1)--(#2);
}

\title[Rational polygons with holes and barriers]
{Billiards and orbit closures for rational polygons with holes and barriers}

\author{Juliet Aygun}
\date{}

\begin{document}

\begin{abstract}
We classify the $GL_2(\mathbb{R})$-orbit closures of the loci of unfoldings of rational polygons with holes and barriers. We show that these orbit closures are either a component of a stratum of translation surfaces or a full locus of holonomy covers of quadratic differentials. One can double a rational polygon with holes and obtain a $k$-differential on a positive genus surface. By Apisa-Aygun, we know the orbit closure of the locus of holonomy covers of $k$-differentials in the component of that stratum containing these doubles. We exploit the symplecticity and algebraic properties of orbit closures to recover enough tangent vectors to obtain the same orbit closure for the unfoldings of rational polygons with holes and barriers therein. We then use the work of Eskin-Mirzakhani-Mohammadi to determine the asymptotics of functions which count periodic billiard trajectories on generic rational polygons with holes and barriers with respect to their length. 
\end{abstract}

\maketitle

\setcounter{tocdepth}{1}
\tableofcontents

\section{Introduction}
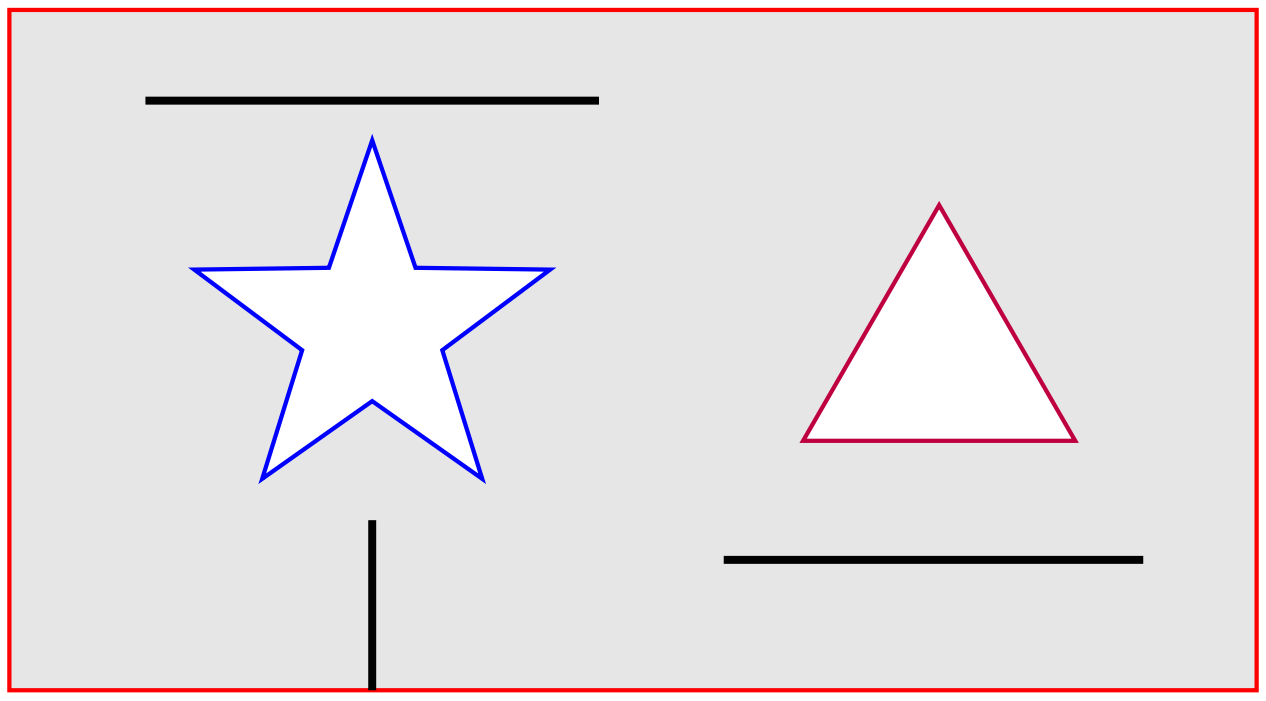
\begin{figure}[ht] 
\centering
\begin{tikzpicture}[scale=0.75]

    % Outer boundary
    \fill[gray!20] (0,0) rectangle (11,6);
    \draw[red, thick] (0,0) rectangle (11,6);

    % Star-shaped hole
    \begin{scope}[shift={(3.2,3.2)}]
        \filldraw[fill=white, draw=blue, thick]
        (90:1.65)
        \foreach \i in {1,...,9}{
            -- ({90+36*\i}:
            {ifthenelse(mod(\i,2)==0,1.65,0.65)})
        }
        -- cycle;
    \end{scope}

    % Triangular hole
    \filldraw[fill=white, draw=purple, thick]
        (7,2.2) -- (9.4,2.2)
        -- (8.2,{2.2+1.2*sqrt(3)}) -- cycle;

    % Free barriers
    \draw[black, line width=1.5pt]
        (1.2,5.2) -- (5.2,5.2);

    \draw[black, line width=1.5pt]
        (6.3,1.15) -- (10,1.15);

    % Attached barrier
    \draw[black, line width=1.5pt]
        (3.2,0) -- (3.2,1.5);

\end{tikzpicture}
\caption{A polygon with two holes, two free barriers,
and one attached barrier.}\label{F:Rationalpoly}
\end{figure}

A \emph{polygon with holes} is a compact connected region in $\mathbb{C}$ whose boundary is a finite disjoint union of simple closed polygonal curves. A \emph{polygon with holes and barriers} $P$ is obtained from taking a polygon with holes and adding in a finite disjoint union of line segments away from vertices, each lying in the interior of $P$ with the exception of at most one endpoint. These line segments are called \emph{barriers}. Both sides of each barrier act as reflecting walls for billiard trajectories and are regarded as distinct boundary edges. If both endpoints of a barrier are contained in the interior of the original polygon with holes, then the barrier is called \emph{free}. If one endpoint of the barrier lies on its boundary, then the barrier is called \emph{attached}. See Figure \ref{F:Rationalpoly}. 

Write $h$ for the number of holes, $b$ for the number of free barriers, and $a$ for the number of attached barriers of $P$, so there are $h+b+1$ total boundary components. Write $m$ for the number of vertices of the original polygon with holes before introducing the barriers. For example, in the case of Figure \ref{F:Rationalpoly}, $m=17$. Let $R(P)\subset O(2)$ be the subgroup generated by reflections across lines through the origin that are parallel to the edges of $P$, including the edges of its holes and barriers. We call $P$ \emph{rational} if $R(P)$ is
finite. Note that rational corner angles alone do not ensure that $R(P)$ is finite. 

Let $\mathcal{P}$ be a connected component of the parameter space of rational polygons with holes and barriers, considered up to translation in $\mathbb{C}$, with fixed combinatorics and fixed edge directions, allowing only their boundary edge lengths, hole positions, and barrier positions to vary. This parameter space has a natural Lebesgue measure class.

If $P$ is rational, then $$R(P) \cong D_k = \langle r,s\mid r^k=s^2=1,\ srs=r^{-1}\rangle$$ for some $k\geq2$. Its \emph{double} $D(P)$, which is constructed by gluing $P$ to its reflection along corresponding edges, is therefore a $k$-differential. See Figure \ref{fig:doubles}. Every $k$-differential $(Y,\xi)$ has a canonical cover $(X,\omega) \to (Y,\xi)$ called its \emph{holonomy cover} under which $\xi$ pulls back to the $k$-th power of the abelian differential $\omega$. See Figure \ref{fig:holonomycover}. We often denote the holonomy cover of $D(P)$ by $U(P)$, and we call $U(P)$ the \emph{unfolding} of $P$.

A \emph{stratum} $\Omega^k\cM_g(\kappa)$ is the space of all $k$-differentials on genus $g$ surfaces whose multiset of singularity orders is $\kappa$. By taking doubles, $\mathcal{P}$ lifts to a locus $D(\mathcal{P})$ in a component $\mathcal C$ of a stratum $\Omega^k\mathcal M_{h+b}(\kappa)$. Let $U(\cP)$ be the locus of unfoldings of $\mathcal{P}$, or equivalently, the locus of holonomy covers of $D(\mathcal{P})$, and let $\cM_{\cP}$ (resp. $\cM_{\cC}$) be the smallest affine invariant subvariety containing $U(\cP)$ (resp. the locus of holonomy covers of $\cC$). 

\begin{thm} \label{T:Main1} Suppose that $h+b\neq0$. When $k$ is odd, $\cM_{\cP}$ is a component of a stratum of translation surfaces. When $k$ is even, $\cM_{\cP}$ is a full locus of holonomy covers of a component of a stratum of quadratic differentials.
\end{thm}

In particular, when $k$ is even, this component of quadratic differentials contains ones arising from taking canonical intermediate $(k/2)$-cyclic branched covers of surfaces in $\cC$ (see \cite[Section 5]{ChenGendron} for construction and computation of the genus and singularity orders of these intermediate covers). 

A $k$-differential without poles of order $\leq -k$, as in our setting, also corresponds to a collection of polygons in $\mathbb{C}$ with sides identified pairwise by translations and rotations by integer multiples of $\frac{2\pi}{k}$. Strata of abelian differentials and quadratic differentials have a natural $GL_2(\mathbb{R})$-action which acts as linear transformations on these polygonal representations. Eskin-Mirzakhani-Mohammadi \cite{EMM} showed that $GL_2(\mathbb{R})$-orbit closures are affine invariant subvarieties. It follows from \cite[Theorem 2.2]{EMM} that $\cM_{\cP}$ is also the $GL_2(\mathbb{R})$-orbit closure of $U(\cP)$.

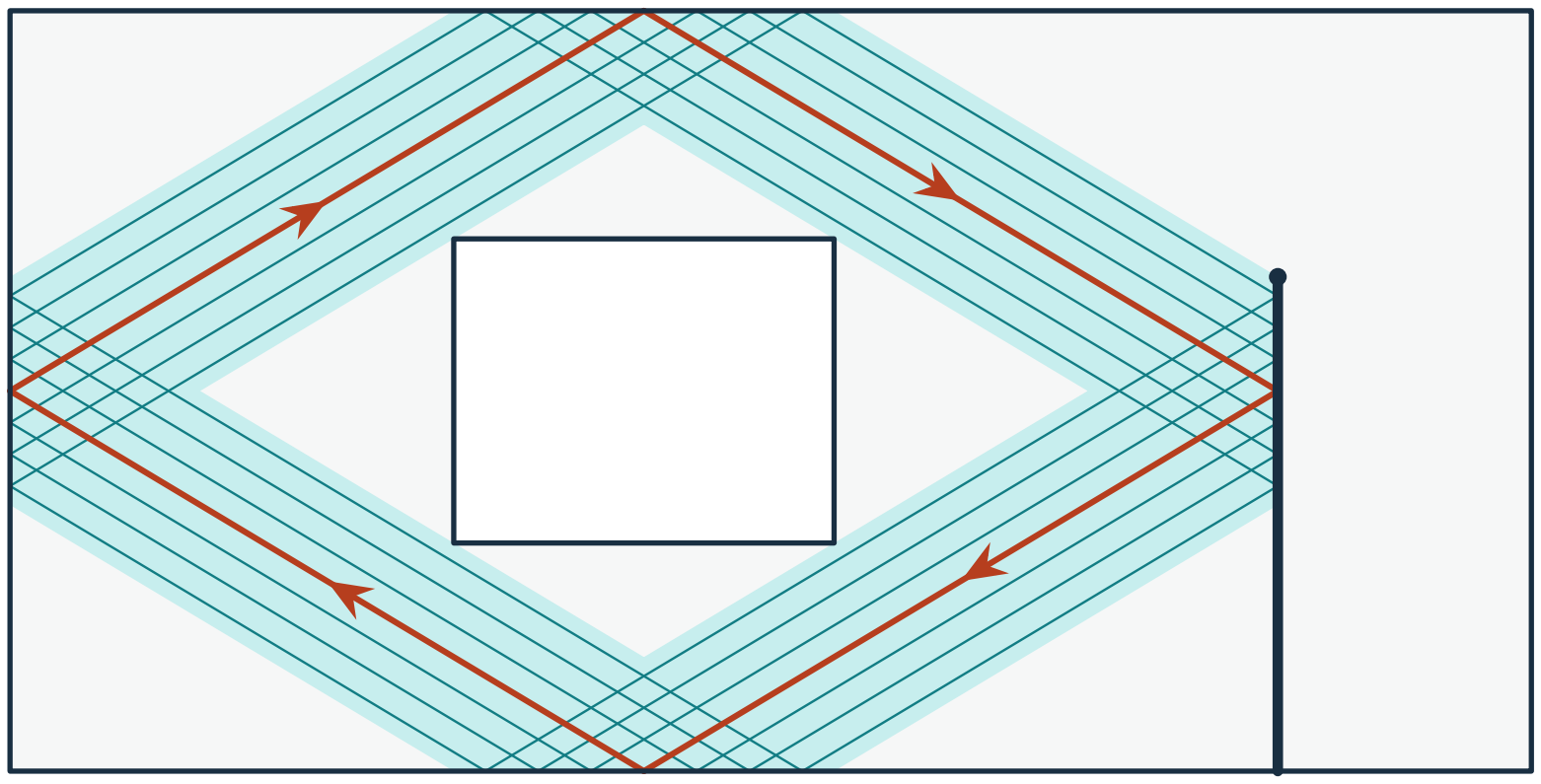
\begin{figure}[ht]
\centering
\begin{tikzpicture}[
    scale=0.85,
    line join=round,
    line cap=round,
    directed/.style={
        postaction={decorate},
        decoration={
            markings,
            mark=at position 0.5 with
            {\arrow{Stealth[length=3mm,width=2.4mm]}}
        }
    }
]

% Colors
\definecolor{ink}{HTML}{192F42}
\definecolor{sea}{HTML}{127D84}
\definecolor{wash}{HTML}{C7EEEE}
\definecolor{orbit}{HTML}{B63E1E}

% Billiard table
\fill[ink!4] (0,0) rectangle (12,6);

% Shaded band of periodic trajectories
\fill[wash]
    (0,2.1)--(6.5,6)--(3.5,6)--(0,3.9)--cycle
    (3.5,6)--(10,2.1)--(10,3.9)--(6.5,6)--cycle
    (10,3.9)--(3.5,0)--(6.5,0)--(10,2.1)--cycle
    (6.5,0)--(0,3.9)--(0,2.1)--(3.5,0)--cycle;

% Nearby parallel periodic trajectories
\foreach \t in {2.25,2.5,2.75,3.25,3.5,3.75}{
    \draw[sea,line width=0.45pt]
        (0,\t)
        --({10-5*\t/3},6)
        --(10,{6-\t})
        --({5*\t/3},0)
        --cycle;
}

% Distinguished periodic trajectory
\draw[orbit,line width=1.15pt,directed]
    (0,3)--(5,6);
\draw[orbit,line width=1.15pt,directed]
    (5,6)--(10,3);
\draw[orbit,line width=1.15pt,directed]
    (10,3)--(5,0);
\draw[orbit,line width=1.15pt,directed]
    (5,0)--(0,3);

% Outer boundary
\draw[ink,line width=1pt]
    (0,0) rectangle (12,6);

% Rectangular hole
\draw[ink,fill=white,line width=1pt]
    (3.5,1.8) rectangle (6.5,4.2);

% Attached barrier
\draw[ink,line width=2pt]
    (10,0)--(10,3.9);

% Free endpoint of the barrier
\fill[ink] (10,3.9) circle (2pt);

\end{tikzpicture}
\caption{A periodic billiard trajectory (red) surrounded by a band of periodic billiard trajectories (teal) of the same
length.}
\label{fig:periodic-band}
\end{figure}

In rational polygons with holes and barriers, periodic billiard trajectories come in bands of nearby parallel periodic trajectories of the same length and direction. See Figure \ref{fig:periodic-band}.

Bands of periodic trajectories lift to cylinders of the same length on the holonomy cover of its double. By Eskin-Mirzakhani-Mohammadi \cite{EMM}, if we know the $GL_2(\mathbb{R})$-orbit closure of a translation surface, we can determine the asymptotics of functions which count cylinders on that surface with respect to their length. Recent announced work of Solan \cite{Sol26} and Zhang \cite{Zha26} implies the stronger asymptotics. By using basic counting relationships between bands on the polygon with holes and barriers and cylinders on its unfolding, Theorem \ref{T:Main2} is an indirect consequence of Theorem \ref{T:Main1}. Let $N_P(L)$ be the number of (bands of) periodic billiard trajectories of length less than $L$ on $P$.

\begin{figure}[htbp]
\centering

% (a) Pentagon with two holes and a free barrier.
\begin{subfigure}{\linewidth}
\centering
\resizebox{\linewidth}{!}{%
\begin{tikzpicture}[
    line join=round,font=\small,
    markedge/.style={
        postaction={decorate},
        decoration={markings,
        mark=at position .56 with {
            \arrow{Stealth[length=3.6pt,width=3pt]}
        }}
    }]

\colorlet{rim}{red}
\colorlet{hole}{blue}

% Center, radius, starting angle, side count,
% labels, outline, fill.
\newcommand{\drawTableBoundary}[7]{%
\begin{scope}[shift={#1}]
\foreach \letter [count=\j from 0] in {#5}{
    \coordinate (C\j) at ({#3-360*\j/#4}:#2);
}
\pgfmathtruncatemacro{\last}{#4-1}

\filldraw[fill=#7,draw=#6,line width=.6pt]
    (C0) \foreach \j in {1,...,\last}{--(C\j)}
    --cycle;

\ifnum\labels=1
\foreach \letter [count=\j from 0] in {#5}{
    \pgfmathtruncatemacro{\following}{mod(\j+1,#4)}
    \pgfmathsetmacro{\normal}{
        90+\mirror*(#3-360*(\j+.5)/#4-90)
    }
    \draw[#6,markedge] (C\j)--(C\following)
        node[midway,shift={(\normal:.18)}] {$\letter$};
}
\fi
\end{scope}}

\foreach \offset/\mirror/\labels in {
    0/1/0,5.95/1/1,11.25/-1/1
}{
\begin{scope}[shift={(\offset,0)},xscale=\mirror]

% Outer pentagon.
\drawTableBoundary{(0,0)}{2.5}{90}{5}
    {a,b,c,d,e}{rim}{black!9}

% Irregular equiangular hexagon.
\begin{scope}[shift={(-.74,1.19)}]
\coordinate (H0) at (0,0);

\foreach \j/\next/\angle/\len in {
    0/1/-12/.43,
    1/2/-72/.35,
    2/3/-132/1.03,
    3/4/-192/.30,
    4/5/-252/.48
}{
    \coordinate (H\next) at
        ([shift={(\angle:\len)}]H\j);
}

\filldraw[fill=white,draw=hole,line width=.6pt]
    (H0)--(H1)--(H2)--(H3)--(H4)--(H5)--cycle;

\ifnum\labels=1
\foreach \letter [count=\j from 0] in {k,l,m,n,o,p}{
    \pgfmathtruncatemacro{\following}{mod(\j+1,6)}
    \pgfmathsetmacro{\normal}{90-(12+60*\j)*\mirror}
    \draw[hole,markedge] (H\j)--(H\following)
        node[midway,shift={(\normal:.19)}] {$\letter$};
}
\fi
\end{scope}

% Square hole.
\drawTableBoundary{(.91,.11)}{.67}{135}{4}
    {s,t,u,v}{green!60!black}{white}

% Free barrier.
\begin{scope}[shift={(0,-1.33)},rotate=18]
\ifnum\labels=0
    \draw[line width=1.15pt] (-.54,0)--(.54,0);
\else
    \fill[white]
        (-.54,0) to[bend left=16] (.54,0)
        to[bend left=16] cycle;
    \draw[markedge]
        (-.54,0) to[bend left=16] (.54,0);
    \draw[markedge]
        (-.54,0) to[bend right=16] (.54,0);
    \node at (0,.27) {$w$};
    \node at (0,-.27) {$x$};
\fi
\end{scope}

\end{scope}
}

\draw[-{Stealth[length=6pt]},line width=.7pt]
    (2.58,0)--(3.37,0);

\end{tikzpicture}%
}
\caption{$P$ is a pentagon with two holes and a free barrier.}
\end{subfigure}

\medskip

% (b) Triangle with a triangular hole and an attached barrier.
\begin{subfigure}{\linewidth}
\centering
\resizebox{\linewidth}{!}{%
\begin{tikzpicture}[
    line join=round,line width=.84pt,
    paired/.style={
        postaction={decorate},
        decoration={markings,
        mark=at position .51 with {
            \arrow{Stealth[length=5.5pt,width=4.8pt]}
        }}
    },
    every node/.style={font=\Large,inner sep=0pt}]

\foreach \pos/\flip/\marked in {
    0/1/0,7.1/1/1,19.75/-1/1
}{
\begin{scope}[shift={(\pos,0)},xscale=\flip]

    \coordinate (A) at (0,0);
    \coordinate (B) at (6,0);
    \coordinate (C) at (60:6);

    \coordinate (D) at (2.42,1.18);
    \coordinate (E) at (3.97,1.18);
    \coordinate (F) at ([shift={(60:1.55)}]D);

    \coordinate (S) at (1.05,0);
    \coordinate (T) at ([shift={(60:1.85)}]S);

    \fill[black!10,even odd rule]
        (A)--(B)--(C)--cycle
        (D)--(E)--(F)--cycle;

    \ifnum\marked=0

        \draw[red] (A)--(B)--(C)--cycle;
        \draw[blue] (D)--(E)--(F)--cycle;
        \draw[line width=1.55pt] (S)--(T);

    \else

        % Outer boundary.
        \begin{scope}[red]
            \draw[paired] (A)--(C);
            \draw[paired] (B)--(C);
            \draw[paired] (A)--(S);
            \draw[paired] (S)--(B);

            \node at (1.18,2.74) {$a$};
            \node at (4.82,2.74) {$i$};
            \node at (.525,-.46) {$h$};
            \node at (3.525,-.39) {$g$};
        \end{scope}

        % Triangular hole.
        \begin{scope}[blue]
            \draw[paired] (D)--(E);
            \draw[paired] (D)--(F);
            \draw[paired] (E)--(F);

            \node at (3.195,.72) {$b$};
            \node at (2.49,2.035) {$c$};
            \node at (3.98,2.035) {$d$};
        \end{scope}

        % Attached barrier.
        \begin{scope}[shift={(S)},rotate=60]
            \fill[white]
                (0,0)
                .. controls (.62,.14) and (1.23,.14)
                .. (1.85,0)
                .. controls (1.23,-.14) and (.62,-.14)
                .. cycle;

            \draw[paired]
                (0,0)
                .. controls (.62,.14) and (1.23,.14)
                .. (1.85,0);

            \draw[paired]
                (0,0)
                .. controls (.62,-.14) and (1.23,-.14)
                .. (1.85,0);

            \node at (.90,.48) {$e$};
            \node at (.85,-.48) {$f$};
        \end{scope}

    \fi
\end{scope}
}

\draw[-{Stealth[length=10pt,width=8pt]},line width=1pt]
    (5.46,2.43)--(6.77,2.43);

\end{tikzpicture}%
}
\caption{$P$ is an equilateral triangle with a hole and an attached barrier.}
\end{subfigure}

\caption{Two examples of rational polygons with holes and barriers $P$ (left) and their corresponding 
doubles $D(P)$ (right). Within each row, edges with
the same label are identified according to the arrows.}
\label{fig:doubles}
\end{figure}
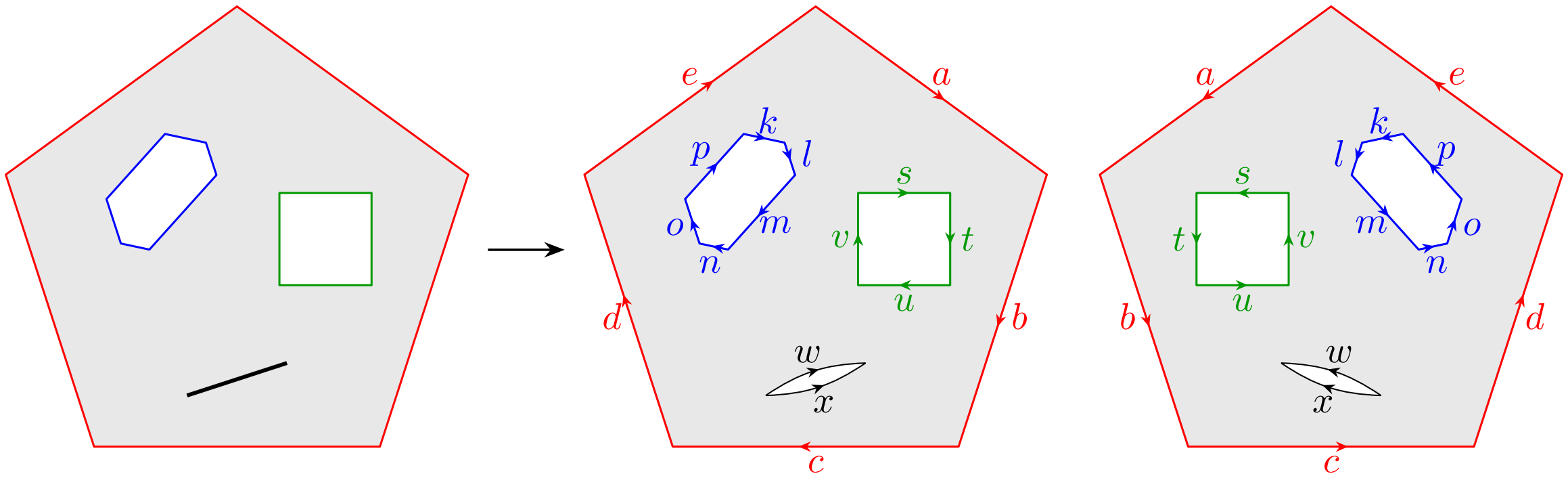
\begin{thm} \label{T:Main2}
    Suppose that $h +b \neq0$. For almost every $P\in\cP$,
$$ N_P(L)
\sim
\frac{\hat{c}\cdot\pi L^2}
{4k^2\cdot\operatorname{Area}(P)}
$$
where $\hat{c}$ is the cylinder Siegel-Veech constant associated to\begin{enumerate}
    \item  the component of the stratum containing $U(P)$ if $k$ is odd or 
    \item the locus of holonomy covers of a component of a stratum of quadratic differentials containing $U(P)$ if $k$ is even.
\end{enumerate}
\end{thm}

Recall that these cylinder Siegel-Veech constants are computable using Eskin-Masur-Zorich \cite{EMZ} and Goujard \cite{Gouj}. One subtlety is that we mark all preimages of vertices of $P$ on $U(P)$, and hence $U(P)$ may contain zeros of order zero. Unmarking these zeros may change the associated cylinder Siegel-Veech constants by Vorobets \cite[Theorem 1.7]{Voro2005}, so it is imperative that they are marked. See Example \ref{ex2} for instance.

\begin{figure}[ht]
\centering
\begin{tikzpicture}[line join=round,scale=.9,
   edge/.style={line width=.88pt,postaction={decorate},
      decoration={markings,mark=at position .5 with
        {\arrow{Stealth[length=4.6pt,width=4pt]}}}},
   every node/.style={inner sep=0pt,font=\large}]
\definecolor{outside}{RGB}{210,31,45}
\definecolor{inside}{RGB}{28,65,211}
\fill[black!8] (0:6) \foreach \t in {60,120,...,300}{--(\t:6)} -- cycle;
\foreach \t in {0,60,...,300}
   \draw[black!42,densely dashed,line width=.4pt] (0,0)--(\t:6);
\foreach \j in {0,1,2}{
  \foreach \m in {0,1}{
    \pgfmathtruncatemacro{\leftid}{mod(\j+3-\m,3)}
    \pgfmathtruncatemacro{\rightid}{mod(\j+\m,3)}
    \begin{scope}[rotate=120*\j,yscale=1-2*\m]
      \coordinate (A) at (-6,0);
      \coordinate (C) at (120:6);
      \coordinate (D) at (-3.58,1.18);
      \coordinate (E) at (-2.03,1.18);
      \coordinate (F) at ([shift={(60:1.55)}]D);
      \coordinate (S) at (-4.95,0);
      \begin{scope}[outside]
        \draw[edge] (A)--(C);
        \node at (-4.79,2.765) {$a_{\leftid}$};
      \end{scope}
      \begin{scope}[inside]
        \fill[white] (D)--(E)--(F)--cycle;
        \draw[edge] (D)--(E);
        \draw[edge] (D)--(F);
        \draw[edge] (E)--(F);
        \node at (-2.805,.88) {$b_{\j}$};
        \node at (-3.475,2.02) {$c_{\leftid}$};
        \node at (-2.135,2.02) {$d_{\rightid}$};
      \end{scope}
      \begin{scope}[shift={(S)},rotate=60]
        \fill[white] (0,0) .. controls (.62,.13) and (1.23,.13) .. (1.85,0)
             .. controls (1.23,-.13) and (.62,-.13) .. cycle;
        \foreach \side/\letter in {1/e,-1/f}{
          \draw[edge,black] (0,0) .. controls (.62,.13*\side) and (1.23,.13*\side) .. (1.85,0);
          \node at (.85,.4*\side) {$\letter_{\leftid}$};
        }
      \end{scope}
    \end{scope}
  }
}
\end{tikzpicture}
\caption{The holonomy cover $U(P)$ of the double $D(P)$ of the equilateral triangle with a triangular hole and attached barrier from Figure \ref{fig:doubles} (B). Edges with the same label are identified, all by translation.}
\label{fig:holonomycover}
\end{figure}
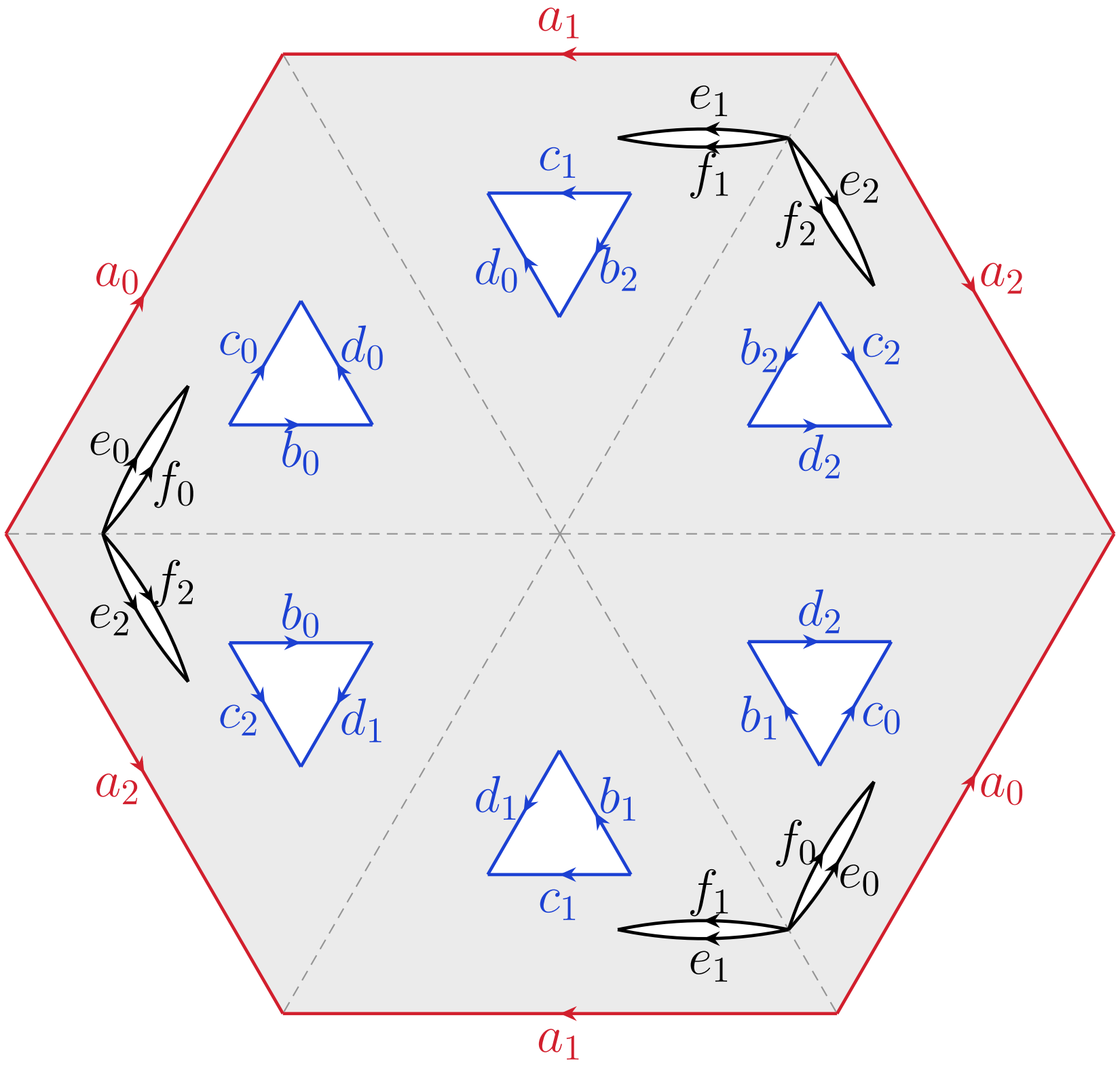

Though we understand much about the dynamics of billiards in rational polygonal domains, considerably less is known about the dynamics of billiards in irrational polygonal domains. Indeed, only recently did Forni \cite{forni2026existenceperiodicorbitbilliards} prove that periodic trajectories exist on every irrational polygon. One approach to studying irrational polygonal domains is to approximate them by rational ones where the tools of Teichm\"uller dynamics are available by unfolding them into translation surfaces. For example, given an irrational polygonal domain with holes and barriers and a sequence of rational approximations $P_i$ such that Theorem \ref{T:Main2} applies to each one, one can ask about the limiting behavior of these asymptotics as $i\to\infty$. Thus, the results of this paper may help us investigate dynamical questions for irrational polygonal domains, in particular, ones with holes and barriers. 

\subsection{Outline of the proof of Theorem \ref{T:Main1}} \label{outline} Apisa-Aygun \cite[Theorem 1.2]{apisa2026componentsstratakdifferentialsorbit} classified $\cM_{\cC}$ when $h+b \neq 0$ and showed it the possibilities of Theorem \ref{T:Main1} when $\cC$ is nonhyperelliptic. Therefore, to prove Theorem \ref{T:Main1}, it suffices to show that $\cM_{\cP}$ contains the locus of holonomy covers of $\cC$ and that $\cC$ is nonhyperelliptic. We show that $\cM_{\cP}$ contains the holonomy covers of $\cC$ by the following steps.  \begin{enumerate}
    \item We determine the real linear subspace $W^J$ that locally cuts out $U(\cP)$ in period coordinates. Since
    $\mathcal{M}_{\mathcal{P}}$ is complex, its tangent space contains the complexification $W$ of $W^J$. This is Lemma \ref{lem:local}.

    \item The subspace $W$ is contained in the eigenspace $E_\zeta$ that locally cuts out the locus of holonomy covers of $\mathcal{C}$. We use symplecticity and algebraic properties of affine invariant subvarieties to recover $E_\zeta$ in the tangent space from $W$.
    This is Proposition \ref{prop:completion}.

    \item Consequently, $\mathcal{M}_{\mathcal{P}}$ contains a nonempty open subset of the locus of holonomy covers of $\mathcal{C}$. Since almost every surface in this locus has orbit closure $\mathcal{M}_{\mathcal{C}}$, it follows that
    $\mathcal{M}_{\mathcal{C}} \subseteq \mathcal{M}_{\mathcal{P}}$. The reverse inclusion follows from $D(\mathcal{P}) \subseteq \mathcal{C}$.
\end{enumerate}
\newpage
\subsection{History} \subsubsection{Counting problems} The topic of counting periodic billiard trajectories on rational billiard tables has attracted interest for several decades. Masur \cite{Masur-cylinder} proved the existence of a periodic billiard trajectory in every rational polygon by showing that every translation surface has a cylinder. Eskin-Masur \cite{EMa} found that functions that count cylinders of length less than $L$ on generic unit area translation surfaces have an asymptotic of $\pi L^2$ times the Siegel-Veech constant. Such constants were later computed by \cite{EMZ} in terms of volumes of boundary strata. Goujard \cite{Gouj} generalized this story and computed Siegel-Veech constants for strata of quadratic differentials. 

 Veech \cite{Vee92} computed asymptotics for functions counting periodic trajectories on regular polygons. Veech \cite{V} and Eskin-Marklof-Witte-Morris \cite{EMWM06} found asymptotics for certain rational isosceles triangles, Athreya-Eskin-Zorich \cite{AEZ} found asymptotics for generic right angled billiards, and Apisa \cite{Apisa-Codim1Hyp} found weak asymptotics for the remaining unknown cases of right and isosceles triangles. Moreover, Eskin-Masur-Schmoll \cite{EMS} found asymptotics for a family of rectangles with an attached barrier. 

\subsubsection{Orbit closures for rational polygons and $k$-differentials} The study of computing orbit closures of unfoldings of rational polygons dates back to Veech \cite{V} who showed that infinitely many rational triangles unfold into surfaces with a closed $GL_2(\mathbb{R})$-orbit. Other examples of triangles with this property were discovered by Ward \cite{Ward}, Kenyon-Smillie \cite{KS}, and Hooper \cite{MR3003678}. The classification of rational acute, right, and isosceles triangles that unfold to Veech surfaces was completed by Kenyon-Smillie \cite{KS} and Puchta \cite{Pu}. 

On the other hand, Mirzakhani-Wright \cite{MirWri2} exhibited infinitely many rational triangles whose unfoldings have dense orbit in a connected component of a stratum of abelian differentials. Eskin-McMullen-Mukamel-Wright \cite{EMMW} discovered examples of rational polygons whose unfoldings have exotic orbit closures. Apisa \cite{Apisa-Codim1Hyp} determined the orbit closures of unfoldings of all remaining rational right and isosceles triangles, as well as those of generic polygons in certain families of quadrilaterals. 

Orbit closures of loci of holonomy covers of positive genus $k$-differentials were first computed in Aygun \cite{Aygun2025_PrimeOrderkDifferentials} when $k$ is prime and genus is at least three. More recently, Apisa-Aygun \cite{apisa2026componentsstratakdifferentialsorbit} classified the orbit closures of all loci of holonomy covers of positive genus $k$-differentials for all $k$ and showed they are as large as possible. They also showed that if a collection of rational angles on a polygon contains a subset of $s$ angles summing to $(s-1)\pi$, then the unfolding of almost every polygon with these angles has an orbit closure as large as possible. Gong-Lin-Sanchez \cite{gong2026translationsurfacesarisingright} computed the orbit closures of right regular prisms, which correspond to $k$-differentials, and found that they are covers of hyperelliptic loci except in the $k=4$ case.

Recently, there is AI generated work for the rest of the orbit closures for loci of unfoldings of rational polygons without holes or barriers \cite{Jaswal2026a, Jaswal2026e, Jaswal2026d,Jaswal2026c,Jaswal2026b}.

\subsection*{Acknowledgements} The author would like to thank her advisor, Ben Dozier, for helpful conversations and his ongoing support and Paul Apisa for suggesting this problem. The author is partially supported by the Simons Dissertation Fellowship. 

\subsection*{AI Disclosure} ChatGPT was initially used to obtain the proof of the orbit closure result (Theorem \ref{T:Main1}). The proofs of the lemmas in Section \ref{S:Lemmas} and in parts of Proposition \ref{prop:completion} were redone and/or simplified by the author, mostly to make the proof more geometric, with some assistance from ChatGPT. The counting result (Theorem \ref{T:Main2}) was proved by the author using Theorem \ref{T:Main1}. ChatGPT was also used to recreate the figures in this paper using the author's input (except for Figures \ref{fig:example} and \ref{F:Ex2} which were created without the author's guidance), came up with and computed Examples \ref{ex1} and \ref{ex2}, and rechecked the author's work for mathematical errors. In particular, ChatGPT generated the Python code implementing the formulas for $a(\mu)$ and $d(\mu)$ from Chen-Möller-Sauvaget-Zagier \cite{MR4145791} for Example \ref{ex2}. The paper is written entirely by the author.

\section{Doubles, symmetries, and period coordinates} \label{S:Lemmas}
The goal of this section is to describe the strata containing the doubles $D(\cP)$ and the unfoldings $U(\cP)$ of $\cP$. We then describe $U(\cP)$ in period coordinates (Lemma \ref{lem:local}). Recall from Outline \ref{outline} that this is a crucial step in the proof of Theorem \ref{T:Main1}. 
\subsection{Strata of the unfoldings} Recall that $P$ is a rational polygon with $h$ holes, $b$ free barriers, $a$ attached barriers, and $m$ edges before adding in the barriers. Since $\chi(P)=1-h-b$, its double $D(P) = (Y,\xi)$ satisfies
$$
 \chi(Y)= 2\chi(P) -\chi(\partial P)=2\chi(P)=2-2(h+b)
$$ by the inclusion-exclusion principle for Euler characteristics, so $h+b$ is the genus of $D(P)$. If the interior angles of the polygons with holes and barriers in $\cP$ are $\alpha_1,\ldots,\alpha_n$, the multiset of singularity orders of the surfaces in $D(\mathcal{P})$ is $\kappa = (m_1,...,m_n)$ where
$$
 m_i=k\left(\frac{\alpha_i}{\pi}-1\right).
$$ In particular, a free barrier contributes two angles of $2\pi$ on $P$ whereas an attached barrier contributes one angle of $2\pi$ at its endpoint in the interior of $P$ and two angles which sum to $\pi$ at its other endpoint. Thus, $n = m+2b+3a$ is the number of singularities on the double. The holonomy group of $D(P)$ is exactly the rotation subgroup of $R(P)$, so $\xi$ is a primitive $k$-differential.

In general, we can compute the genus and the list of singularity orders of a holonomy cover of a $k$-differential. The following is an application of the Riemann-Hurwitz formula from Bainbridge-Chen-Gendron-Grushevsky-M\"oller \cite{BCGGM-k-diff}.

\begin{prop} \label{P:RH} Given a primitive $k$-differential in the stratum $\Omega^k\mathcal{M}_g(m_1,...,m_n)$, the holonomy cover lives in the stratum $\Omega^1\cM_{\hat{g}}(\hat{\kappa})$ where
\begin{enumerate} 
    \item the genus $\hat{g}$ is $$\hat{g} = 1+k(g-1) +\frac{1}{2}\left(kn-\sum_{j=1}^{n}\emph{gcd}(m_j,k)\right).$$ 
    \item the multiset of orders of singularities $\hat{\kappa}$  is $$\hat{\kappa} = (\underbrace{\hat{m}_1,...,\hat{m}_1}_{\emph{gcd}(m_1,k)}, \underbrace{\hat{m}_2,...,\hat{m}_2}_{\emph{gcd}(m_2,k)},...,\underbrace{\hat{m}_n,...,\hat{m}_n}_{\emph{gcd}(m_n,k)})$$ where $\hat{m}_j:=\frac{m_j+k}{\emph{gcd}(m_j,k)}-1.$
\end{enumerate}
\end{prop}
For this paper, suppose that $U(P)$ is the pair $(X,\omega)$. Let $\tau$ be the generator for the cyclic deck group on $U(P)=(X,\omega)$ such that $\tau^*\omega=\zeta\omega$ where $\zeta = e^{\frac{2\pi i}{k}}$. Let $\Sigma$ be the set of all preimages of the vertices of $P$ and
write
$$p:H^1(X,\Sigma;\mathbb{C})\longrightarrow H^1(X;\mathbb{C})
$$
for the natural projection map to absolute cohomology. Let $E_\lambda$ (resp. $E^{\text{abs}}_\lambda$) be the $\lambda$-eigenspace of $\tau^*$ in $H^1(X,\Sigma;\mathbb{C})$ (resp. $H^1(X;\mathbb{C})$). Locally, the locus of holonomy covers of $\Omega^k\cM_g(\kappa)$ is modeled in $E_{\zeta}$ using period coordinates (see \cite{Ngu}). 

\subsection{The locus of unfoldings} Here, we will determine the real subspace in $E_{\zeta}$ which locally cuts out $U(\cP)$ (Lemma \ref{lem:local}). We first introduce relevant notation. 

Fix a side of $P$ and, up to rotating it, assume that its direction is horizontal. Let $\sigma$ denote the corresponding horizontal reflection symmetry of $U(P)$ so that
$$
\sigma^*\overline{\omega}=\omega, 
\qquad
\sigma\tau\sigma=\tau^{-1}.
$$
Note that $D_k \cong \langle \tau, \sigma \rangle$. The map
$$J(v)=\sigma^*\overline v$$

for $v\in H^1(X,\Sigma;\mathbb{C})$ is therefore an antilinear involution, even when restricted to $E_\zeta$.  Geometrically, $J$ takes a flat surface and produces its mirror image. Surfaces in $U(\cP)$, in particular, are fixed by $J$. For each $f\in D_k$, let $\iota_f:P\to X$ be the inclusion map for the corresponding copy of $P$ in $U(P)$. Define
$$A_0:=\sum_{f\in D_k}
   (\iota_f)_*H_1(P;\mathbb{R})
 \subset H_1(X;\mathbb{R}).$$
Geometrically, $A_0$ is spanned by loops around the holes and free barriers which remain inside a single embedded copy of $P$ in $U(P)$.

\begin{figure}[htbp]
\centering
\begin{tikzpicture}[
    scale=.9,
    line join=round,
    line cap=round,
    font=\large,
    directed/.style={
        postaction={decorate},
        decoration={
            markings,
            mark=at position .50 with {
                \arrow{Stealth[length=4pt,width=4pt]}
            }
        }
    },
    side/.style={
        directed,red,line width=.65pt
    },
    bank/.style={
        directed,black,line width=.65pt
    },
    hole/.style={
        directed,blue,line width=.65pt
    },
    Aloop/.style={
        holeloop,line width=1.35pt
    },
    Bloop/.style={
        slitloop,line width=1.35pt
    }
]

%----------------------------------------
% Background of the unfolding
%----------------------------------------

\fill[black!7]
    (0:6)
    \foreach \t in {60,120,...,300}{
        --(\t:6)
    }
    --cycle;

%----------------------------------------
% Dashed seams between polygon copies
%----------------------------------------

\foreach \t in {0,60,...,300}{
    \draw[gray!70,dashed,thin]
        (0,0)--(\t:6);
}

%----------------------------------------
% Three rotationally symmetric sectors
%----------------------------------------

\foreach \i in {0,1,2}{

    \pgfmathtruncatemacro{\j}{mod(\i+1,3)}
    \pgfmathtruncatemacro{\k}{mod(\i+2,3)}

    \begin{scope}[rotate=120*\i]

        %--------------------------------
        % Outer boundary edges
        %--------------------------------

        \draw[side] (180:6)--(120:6);
        \draw[side] (180:6)--(240:6);

        \node[red] at (150:5.48) {$a_{\i}$};
        \node[red] at (210:5.48) {$a_{\k}$};

        %--------------------------------
        % First triangular hole
        %--------------------------------

        \begin{scope}[shift={(150:3.06)}]

            \fill[white]
                (90:.83)
                --(210:.83)
                --(330:.83)
                --cycle;

            \draw[hole]
                (210:.83)--(90:.83);

            \draw[hole]
                (330:.83)--(90:.83);

            \draw[hole]
                (210:.83)--(330:.83);

            % Edge labels

            \node[blue] at (150:.706) {$c_{\i}$};
            \node[blue] at (30:.706)  {$d_{\i}$};
            \node[blue] at (270:.706) {$b_{\i}$};

            % Generator of A_0

            \draw[Aloop]
                (0,0) circle[radius=1.04];

        \end{scope}

        %--------------------------------
        % Second triangular hole
        %--------------------------------

        \begin{scope}[shift={(90:3.06)}]

            \fill[white]
                (30:.83)
                --(150:.83)
                --(270:.83)
                --cycle;

            \draw[hole]
                (30:.83)--(150:.83);

            \draw[hole]
                (270:.83)--(150:.83);

            \draw[hole]
                (30:.83)--(270:.83);

            % Edge labels

            \node[blue] at (90:.706)  {$c_{\j}$};
            \node[blue] at (210:.706) {$d_{\i}$};
            \node[blue] at (330:.706) {$b_{\k}$};

            % Generator of A_0

            \draw[Aloop]
                (0,0) circle[radius=1.04];

        \end{scope}

        %--------------------------------
        % Attached barriers
        %--------------------------------

        \foreach \s/\n in {1/\i,-1/\k}{

            \begin{scope}[yscale=\s]

                % White interior of the slit

                \fill[white]
                    (-4.94,0)
                    .. controls
                        (-4.75,.56)
                        and (-4.45,1.09)
                    .. (-4.07,1.507)
                    .. controls
                        (-4.26,.95)
                        and (-4.56,.42)
                    .. cycle;

                % First side of the slit

                \draw[bank]
                    (-4.94,0)
                    .. controls
                        (-4.75,.56)
                        and (-4.45,1.09)
                    .. (-4.07,1.507);

                % Second side of the slit

                \draw[bank]
                    (-4.94,0)
                    .. controls
                        (-4.56,.42)
                        and (-4.26,.95)
                    .. (-4.07,1.507);

                % Slit labels

                \node at (-4.89,.82) {$e_{\n}$};
                \node at (-4.13,.59) {$f_{\n}$};

            \end{scope}
        }

        %--------------------------------
        % Generator of B surrounding
        % the two attached barriers
        %--------------------------------

        \draw[Bloop]
            (-4.44,0)
            ellipse[
                x radius=.80,
                y radius=1.93
            ];

    \end{scope}
}

\end{tikzpicture}

\caption{A collection of curves on $U(P)$ whose homology classes generate $A$.
}

\label{fig:generators-of-A}
\end{figure}
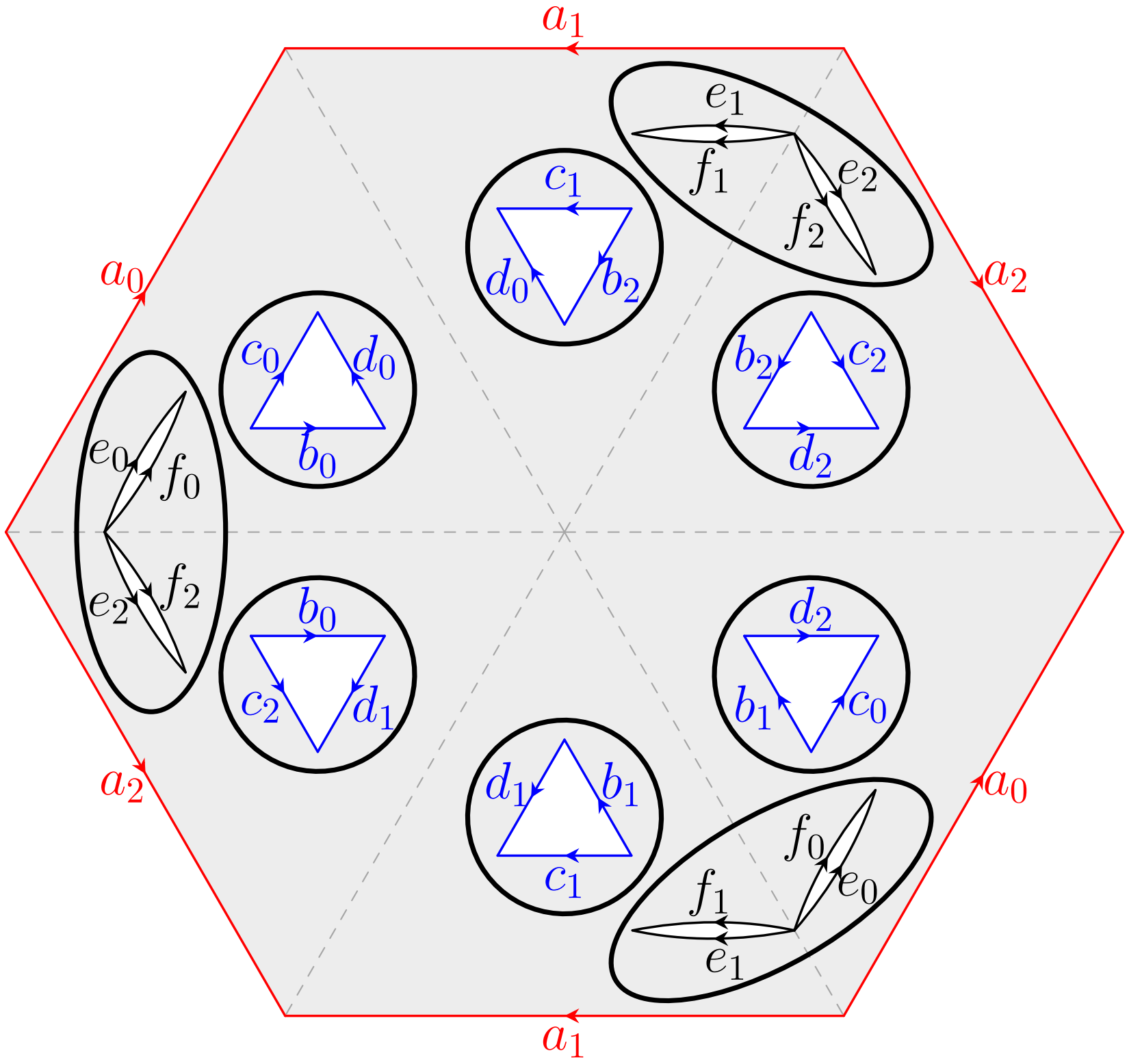

The preimage of an attached barrier in $D(P)$ is a concatenation of two slits glued together. See Figure \ref{fig:doubles}. We can consider $a$ curves on $D(P)$ around such concatenations of slits, all of which can be taken to be pairwise disjoint and disjoint from every curve generating $A_0$. Let $B\subseteq H_1(X;\mathbb{R})$ be the subspace spanned by the homology classes of the curves in the lifts to $U(P)$ of those $a$ curves on $D(P)$. Set $$A:=A_0+B.$$ See Figure \ref{fig:generators-of-A} for the curves we described which together generate $A$.

\begin{lem}\label{lem:isotropic}
The subspace $A$ is isotropic and invariant under the action of $D_k$ on $U(P)$. Moreover, $\int_{c}\omega=0$ for every $c\in A$.
\end{lem}

\begin{proof}
Consider the generating set of curves described above. Since they are a pairwise disjoint set of curves, $A$ is isotropic. The dihedral group $D_k$ permutes the copies of $P$ and hence permutes the set, so $D_k$ preserves $A$.

On each copy of $P$, $\omega$ is the differential of its planar developing coordinate and therefore has zero integral along each loop generating $A_0$. Moreover, curves around concatenations of slits have zero periods, so likewise is true for the curves generating $B$. Thus $\omega$ vanishes on $A$.
\end{proof}

Set $$W:=E_{\zeta} \cap p^{-1}(\Ann(A)\bigr)$$ where $\Ann(A)=\{\eta\in H^1(X;\mathbb{C}):\eta(a)=0 \: \forall a\in A\}.$ In other words, $W$ consists of deformations in $E_{\zeta}$ that preserve the zero periods of those curves around the holes, the free barriers, and the concatenations of slits which span $A$. 

\begin{lem}\label{lem:local}
In period coordinates, $U(\cP)$ is locally an open subset of $$W^J:=\{v\in W:J(v)=v\} \subseteq E_\zeta.$$ In particular, $\emph{span}_{\mathbb{C}} T_{U(P)}U(\cP)=W.$
\end{lem}

\begin{proof}
By the previous lemma, $D_k$ preserves $A$ and thus $J$ preserves $p^{-1}(\Ann(A))$. Since $J$ additionally preserves $E_\zeta$, $W$ is $J$-invariant. Moreover, $U(\cP)$ belongs to $W^J$ in period coordinates because of the horizontal reflection symmetry and the vanishing periods on $A$.

Conversely, for showing that locally $W^J$ belongs to $U(\cP)$ in period coordinates, it suffices to show that $\dim_{\mathbb R} W^J \leq m-2 + 3b+2a$ by the following sublemma.

\begin{sublem}
    $\emph{dim}_{\mathbb{R}}(U(\cP)) =  m-2 + 3b+2a$.
\end{sublem}
\begin{proof}
    There are $m$ side length variables in total, and there is one complex closure equation, which becomes two real closure equations, for each of the $h+1$ boundary components before adding in the barriers. Translating the position of the $h$ inner boundary components adds $2h$ real parameters. Each free barrier contributes one length parameter and two real translation parameters, and each attached barrier contributes one length parameter and one real parameter for the position of its attached endpoint along the boundary edge. Therefore $$\dim_{\mathbb{R}}\cP=m-2(h+1)+2h + 3b+2a=m-2+3b+2a.$$ Since $U(\cP)$ is locally homeomorphic to $\cP$, the claim follows.
\end{proof}

Fix a local marking at $U(P)$. A \emph{boundary arc} is an arc on $U(P)$ that projects to a boundary edge of $P$. Now consider an arbitrary $v \in W^J$.

\begin{sublem} \label{SL:boundaryarc}
    For each boundary arc $e$, there is some integer $j_e$ such that $v(e)=\zeta^{j_e}\overline{v(e)}$. In particular, $j_e$ satisfies $\tau^{j_e}\sigma(e) = e$ where $\tau^{j_e}\sigma$ is the reflection across the edge $e$.
\end{sublem} 
\begin{proof}
    Since $v\in E_\zeta$, $e$ satisfies $v(\tau^j e)=\zeta^jv(e).$ Since $J(v)=v$, we have $v(\sigma e)=\overline{v(e)}.$ Because $e$ is a boundary arc on $U(P)$, by the construction of the unfolding, $e$ is fixed pointwise by a reflection in $D_k$. Since every reflection in $D_k$ is of the form $\tau^{j_e}\sigma$ for some $j_e \in \mathbb{Z}$, we have that $\tau^{j_e}\sigma e=e$.

Consequently,
$$
\begin{aligned}
v(e)
&=v(\tau^{j_e}\sigma e)\\
&=\zeta^{j_e}v(\sigma e)\\
&=\zeta^{j_e}\overline{v(e)}.
\end{aligned}
$$ 
\end{proof}

Thus, the period of each boundary arc contributes at most one real parameter in $W^J$ per boundary edge on $P$. Additionally, because $v$ vanishes on $A_0$, the sum of the periods of the boundary edges in a boundary component of a copy of $P$ is zero. 

The following sublemma will allow us to deduce that the periods of the two boundary edges corresponding to an attached barrier contribute one, instead of two, real parameters for $W^J$.

\begin{sublem} \label{sl:gamma}
    If $\gamma$ is a lift of the two sides of an attached barrier in a copy of $P$ in $U(P)$, then $v(\gamma) = 0$.
\end{sublem}
\begin{proof}
Moreover, $\gamma$ is a slit in a copy of $P$. Let $\alpha$ be a small arc surrounding the barrier in this copy of $P$ with endpoints on the original boundary edge $d$ before adding barriers on opposite sides of the attached endpoint $y$. Let $s\in D_k$ be the reflection along $d$. This reflection fixes $d$ pointwise.  See Figure \ref{fig:reflected-arcs}.

By construction, $\alpha-s\alpha$ is a closed curve whose homology class belongs to $B$. Moreover, $\alpha$ is homotopic relative to its endpoints to the concatenation $\delta_1*\gamma*\delta_2$ where $\delta_1$ and $\delta_2$ are segments of the attaching edge.  See Figure \ref{fig:reflected-arcs}. Since $s$ fixes these segments pointwise, we have in absolute homology that
$$
[\alpha-s\alpha]=[\gamma-s\gamma]\in B.
$$
Since $v$ vanishes on $B$, it follows that
$$
v(\gamma)=v(s\gamma).
$$
Writing $s=\tau^{\ell}\sigma$ for some $\ell$, since $v\in W^J$ and hence $J(v) = \sigma^*\bar{v} =v$, we obtain
$$
v(\gamma)=v(s\gamma)= \zeta^{\ell}v(\sigma\gamma)=\zeta^{\ell}\overline{v(\gamma)}.
$$
On the other hand, applying Sublemma \ref{SL:boundaryarc} to both sides of the barrier yields
$$
v(\gamma)=\zeta^j\overline{v(\gamma)}
$$
for some $j \in \mathbb{Z}$ such that $\tau^j\sigma(\gamma) = \gamma$ which is the reflection across the lift of the barrier corresponding to $\gamma$. Since $d$ and the barrier are not parallel, the two reflections along those edges $s=\tau^\ell \sigma$ and $\tau^j \sigma$ are different. Thus, $j\not\equiv \ell\mod{k}$. Consequently, $v(\gamma)=0$ since $\zeta^j\overline{v(\gamma)} =\zeta^\ell\overline{v(\gamma)}$ by the equalities above. 
\end{proof}
So the two boundary arcs forming $\gamma$ have opposite periods anywhere in $W^J$. Furthermore, this and Sublemma \ref{SL:boundaryarc} imply that each attached barrier contributes at most one real parameter. Moreover, there are $m+a$ boundary edges arising from the original polygon with holes after subdividing at the attached endpoints and removing the barriers. These edges contribute at most one additional real parameter each by Sublemma \ref{SL:boundaryarc}. Additionally, each free barrier contributes at most one real parameter since the sum of the periods of the two boundary edges of free barriers must sum to zero since they form a loop in $A_0$. 

Thus, the periods of all the boundary arcs are determined by at most $(m+a)+a+b$ real parameters. The closure equations for the $h+1$ original boundary components coming from the fact that $W^J \subset p^{-1}(\Ann(A))$ impose two independent real constraints per boundary component. Therefore, the space of all periods of boundary arcs of elements in $W^J$ has real dimension at most $(m+a) + a+b-2(h+1)$. 

Choose $h+b$ pairwise disjoint (in their interiors) arcs in an embedded copy of $P$ that are bounded by vertices that connect each inner boundary component to the outer boundary component on $P$. The period of each connecting arc contributes at most two real parameters in $W^J$. Let $\beta$ be one of these $h+b$ arcs. Because $v \in E_{\zeta}$ and $J(v) = v$, $v$ applied to any arc in the $D_k$ orbit of $\beta$ is determined by $v(\beta)$.

% Requires graphicx, tikz, and \usetikzlibrary{decorations.markings,arrows.meta}.
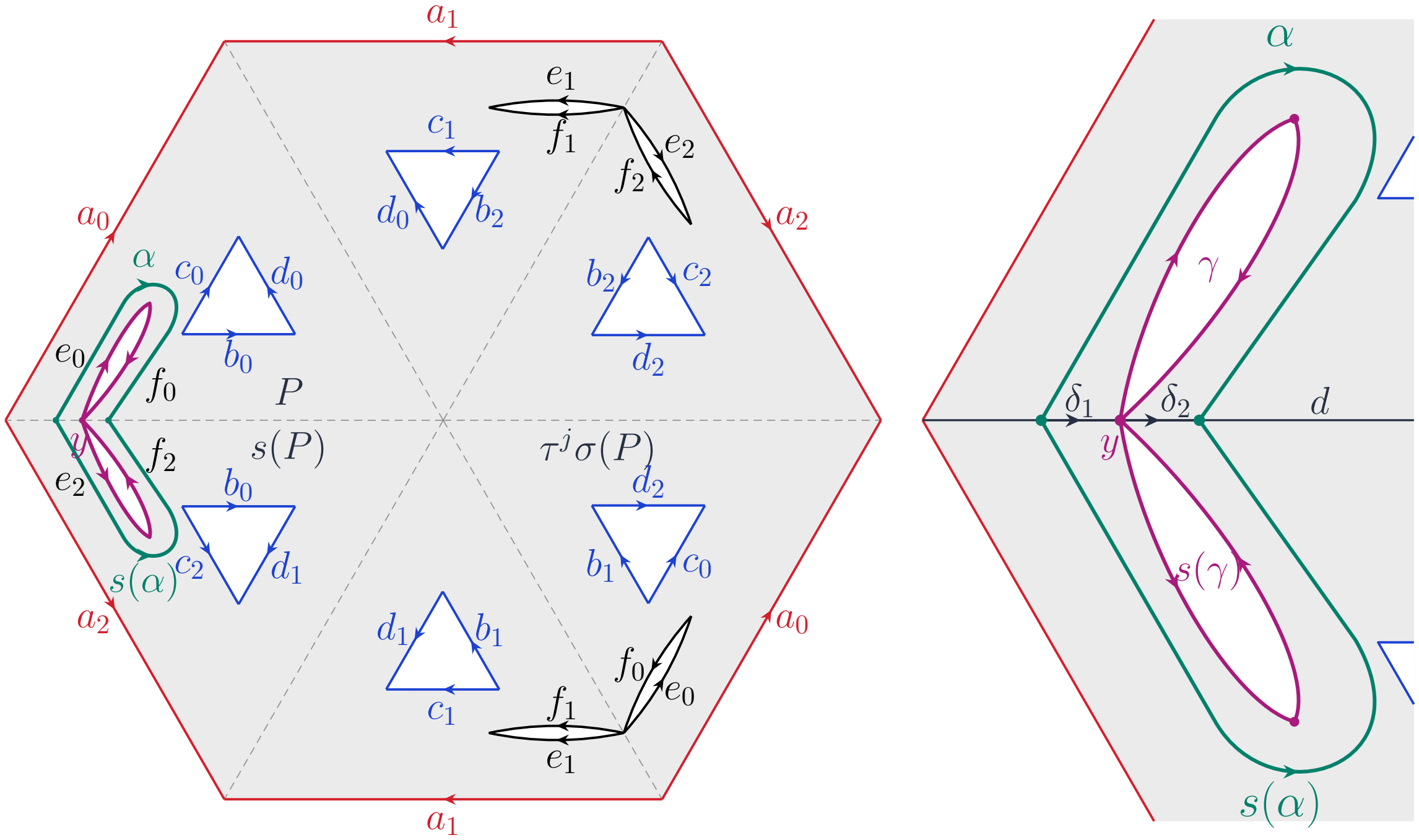
\begin{figure}[htbp]
\centering
\resizebox{\linewidth}{!}{%
\begin{tikzpicture}[line join=round,scale=.95,
   edge/.style={line width=.88pt,postaction={decorate},
      decoration={markings,mark=at position .5 with
        {\arrow{Stealth[length=4.6pt,width=4pt]}}}},
   every node/.style={inner sep=0pt,font=\large}]
\definecolor{outside}{RGB}{210,31,45}
\definecolor{inside}{RGB}{28,65,211}
\definecolor{arcgreen}{RGB}{0,128,106}
\definecolor{arcplum}{RGB}{168,26,124}
\definecolor{ink}{RGB}{39,48,66}
\tikzset{travel/.style={postaction={decorate},decoration={markings,
 mark=at position .50 with {\arrow{Stealth[length=5.6pt,width=5pt]}}}},
 trace/.style={travel,line width=1.36pt,line cap=round}}
\fill[black!8] (0:6) \foreach \t in {60,120,...,300}{--(\t:6)} -- cycle;
\foreach \t in {0,60,...,300}
   \draw[black!42,densely dashed,line width=.4pt] (0,0)--(\t:6);
\foreach \j in {0,1,2}{
  \foreach \m in {0,1}{
    \pgfmathtruncatemacro{\leftid}{mod(\j+3-\m,3)}
    \pgfmathtruncatemacro{\rightid}{mod(\j+\m,3)}
    \begin{scope}[rotate=120*\j,yscale=1-2*\m]
      \coordinate (A) at (-6,0);
      \coordinate (C) at (120:6);
      \coordinate (D) at (-3.58,1.18);
      \coordinate (E) at (-2.03,1.18);
      \coordinate (F) at ([shift={(60:1.55)}]D);
      \coordinate (S) at (-4.95,0);
      \begin{scope}[outside]
        \draw[edge] (A)--(C);
        \node at (-4.79,2.765) {$a_{\leftid}$};
      \end{scope}
      \begin{scope}[inside]
        \fill[white] (D)--(E)--(F)--cycle;
        \draw[edge] (D)--(E);
        \draw[edge] (D)--(F);
        \draw[edge] (E)--(F);
        \node at (-2.805,.88) {$b_{\j}$};
        \node at (-3.475,2.02) {$c_{\leftid}$};
        \node at (-2.135,2.02) {$d_{\rightid}$};
      \end{scope}
      \ifnum\j=0
        \begin{scope}[shift={(S)}]
          \fill[white] (0,0) .. controls (.21,.67) and (.68,1.50) .. (.925,1.602)
             .. controls (.995,1.33) and (.54,.55) .. (0,0) --cycle;
          \draw[trace,arcplum] (0,0) .. controls (.21,.67) and (.68,1.50) .. (.925,1.602);
          \draw[trace,arcplum] (.925,1.602) .. controls (.995,1.33) and (.54,.55) .. (0,0);
          \draw[trace,arcgreen] (-.36,0) -- (.565,1.602)
            .. controls (.84,2.08) and (1.56,1.86) .. (1.19,1.22) -- (.36,0);
          \node at (-.16,.88) {$e_{\leftid}$};
          \node at (1.08,.48) {$f_{\leftid}$};
          \node[arcgreen] at (.85,2.22) {\ifnum\m=0 $\alpha$\else $s(\alpha)$\fi};
        \end{scope}
      \else
        \begin{scope}[shift={(S)},rotate=60]
          \fill[white] (0,0) .. controls (.62,.13) and (1.23,.13) .. (1.85,0)
             .. controls (1.23,-.13) and (.62,-.13) .. cycle;
          \foreach \side/\letter in {1/e,-1/f}{
            \pgfmathtruncatemacro{\reversebank}{(\side<0)&&(\leftid!=1)}
            \ifnum\reversebank=1
              \draw[edge,black] (1.85,0) .. controls (1.23,-.13) and (.62,-.13) .. (0,0);
            \else
              \draw[edge,black] (0,0) .. controls (.62,.13*\side) and (1.23,.13*\side) .. (1.85,0);
            \fi
            \node at (.85,.4*\side) {$\letter_{\leftid}$};
          }
        \end{scope}
      \fi
    \end{scope}
  }
}
\node[arcplum,font=\large] at (-4.986,-.350) {$y$};
\foreach \x in {-5.31,-4.59} \fill[arcgreen] (\x,0) circle[radius=1.25pt];
\foreach \x in {-4.95} \fill[arcplum] (\x,0) circle[radius=1.25pt];
% The lower right copy is obtained by rotating the lower left by 120 degrees.
\node[ink,font=\large] at (-2.12,.395) {$P$};
\node[ink,font=\large] at (-2.12,-.395) {$s(P)$};
\node[ink,font=\large] at (2.12,-.395) {$\tau^{j}\sigma(P)$};
% Two adjacent copies with the two sides of the attachment drawn at their common planar position y.
\begin{scope}[shift={(9.28,0)},scale=2.58]
\foreach \sign in {1,-1}{
 \begin{scope}[yscale=\sign]
  \fill[black!8] (-1.05,0)--(.18,2.13042)--(1.56,2.13042)--(1.56,0)
    --(0,0) .. controls (.60,.55) and (1.055,1.33) .. (.925,1.602)
    .. controls (.58,1.50) and (.10,.67) .. (0,0)--cycle;
  \draw[outside,line width=.88pt] (-1.05,0)--(.18,2.13042);
  \filldraw[fill=white,draw=inside,line width=.88pt] (1.56,1.50909)--(1.37,1.18)--(1.56,1.18);
  \draw[ink,line width=.7pt] (-1.05,0)--(0,0) (0,0)--(1.56,0);
  \draw[trace,arcgreen] (-.42,0)--(.505,1.602)
    .. controls (.80,2.113) and (1.64,1.843) .. (1.25,1.168)--(.42,0);
  \draw[trace,arcplum] (0,0) .. controls (.10,.67) and (.58,1.50) .. (.925,1.602);
  \draw[trace,arcplum] (.925,1.602) .. controls (1.055,1.33) and (.60,.55) .. (0,0);
  \fill[arcplum] (.925,1.602) circle[radius=.74pt];
  %\node[arcplum,font=\normalsize] at (.91,1.725) %{\ifnum\sign=1 $t$\else $s(t)$\fi};
  \node[arcgreen,font=\Large] at (.85,2.042) {\ifnum\sign=1 $\alpha$\else $s(\alpha)$\fi};
  \node[arcplum,font=\large] at (.47,.80) {\ifnum\sign=1 $\gamma$\else $s(\gamma)$\fi};
 \end{scope}
}
  \draw[travel,ink,line width=.9pt] (-.42,0)--(0,0);
  \draw[travel,ink,line width=.9pt] (0,0)--(.42,0);
  \foreach \x/\l/\col/\dx in {-.42/x/arcgreen/-.085,.42/z/arcgreen/.16,0/y/arcplum/-.078}{
    \fill[\col] (\x,0) circle[radius=.86pt];
    \node[\col] at (\x+\dx,-.135) {};
  }
\node[arcplum,font=\large] at (-.055,-.145) {$y$};
  \node[ink] at (-.213,.105) {$\delta_1$};
  \node[ink] at (.296,.105) {$\delta_2$};
  \node[ink] at (1.06,.106) {$d$};
\end{scope}
\end{tikzpicture}%
}
\caption{The unfolding $U(P)$ (left) and the details regarding the attached barrier (right) from Sublemma \ref{sl:gamma}.}
\label{fig:reflected-arcs}
\end{figure}
The boundary arcs and the $D_k$ translates of the additional $h+b$ arcs form a connected graph containing every vertex of $U(P)$. Since cutting each copy of $P$ along these arcs yields a disk, the complement of this graph in $U(P)$ consists of open disks. Therefore, these arcs generate the relative homology of $U(P)$ and their periods uniquely determine $v$. We obtain
$$
\dim_{\mathbb{R}}W^J
\leq (m+a)+a+b-2(h+1)+2(h+b)=m-2+3b+2a
$$
and conclude that, in a neighborhood, $U(\cP)$ coincides with $W^J$.

To prove the final claim of Lemma \ref{lem:local}, since $J$ is an 
antilinear involution on $W$, every $v\in W$ can be written as
$$
v=\frac{v+J(v)}{2}+i\frac{v-J(v)}{2i}.
$$
Since $J^2=\operatorname{id}$ and $J$ is antilinear, we have that
$$
J\left(\frac{v+J(v)}{2}\right)=\frac{v+J(v)}{2}
\quad\text{and}\quad
J\left(\frac{v-J(v)}{2i}\right)=\frac{v-J(v)}{2i}.
$$
Therefore, both parts belong to $W^J$ and thus $
\operatorname{span}_{\mathbb{C}}T_{U(P)}U(\mathcal{P})
=W.$
\end{proof}

\section{Orbit closures of the unfoldings}

Recall from Outline \ref{outline} that, if we show $\cM_{\cP} = \cM_{\cC}$, we can use Apisa-Aygun \cite[Theorem 1.2]{apisa2026componentsstratakdifferentialsorbit} to determine $\cM_{\cP}$. To prove this equality, it suffices to recover $E_\zeta$ in $T\cM_{\cP}$ (Proposition \ref{prop:completion}). This generalizes the comparison in Mirzakhani-Wright \cite[Lemma 6.3]{MirWri2} for polygons without holes or barriers.

We will exploit the following established facts and use that $W$ lies in $T\cM_{\cP}$. Recall that orbit closures are affine invariant submanifolds, and each stratum contains only countably many of them \cite[Theorem 2.1 and Proposition 2.16]{EMM}. Their tangent spaces are complex subspaces defined over $\mathbb{R}$ \cite[Theorem 2.1]{EMM}. Lastly, the absolute projection of such a tangent space is symplectic \cite[Theorem 1.4]{AEM}. 

\subsection{Recovering tangent vectors}

Recall that the symplectic form on absolute cohomology is the bilinear intersection pairing.
For a subspace $D$ of a symplectic space $V$, write $D^{\perp_V}$ for
its symplectic orthogonal. The subspace $D$ is \emph{symplectic} if
the restriction of the intersection form to $D$ is nondegenerate, \emph{isotropic}
if $D\subseteq D^{\perp_V}$, and \emph{coisotropic} if
$D^{\perp_V}\subseteq D$.

\begin{prop}\label{prop:completion}
$T_{U(P)}\cM_{\cP}$ contains $E_\zeta$.
\end{prop}

\begin{proof}
Set
$$V:=E^{\mathrm{abs}}_\zeta+E^{\mathrm{abs}}_{\bar\zeta},
 \qquad S:=p(T_{U(P)}\cM_{\cP})\cap V.
$$
For $k=2$, $E^{\mathrm{abs}}_\zeta$ and $E^{\mathrm{abs}}_{\bar\zeta}$ coincide. For $k>2$ their sum is direct. 
\begin{sublem} \label{sl:sympl}
    $V$ is symplectic.
\end{sublem}
\begin{proof}
    Because the intersection form is invariant under $\tau^*$, for $u\in E_\lambda^{\mathrm{abs}}$ and $v\in E_\mu^{\mathrm{abs}}$,
$$
\langle u,v\rangle
=\langle\tau^*u,\tau^*v\rangle
=\lambda\mu\langle u,v\rangle.
$$

Thus, two eigenspaces pair trivially unless their eigenvalues are conjugates of each other. Therefore, every element of $V$ pairs trivially with all eigenspaces outside of $V$. Hence, by the nondegeneracy of the intersection form on $H^1(X;\mathbb{C})$, its restriction to $V$ must also be nondegenerate.
\end{proof}
\begin{sublem}
    $T_{U(P)}\cM_{\cP}$ is $\tau^*$-invariant. 
\end{sublem}
\begin{proof}
    We first choose $P \in \cP$ from the start so that $U(P)$ lies outside of the self-intersection locus of $\cM_{\cP}$. In particular, since $\cM_{\cP}$ is the smallest affine invariant subvariety containing $U(\cP)$, and the self-intersection locus is a finite union of smaller affine invariant subvarieties, some $U(P)$ lies outside of this locus by the definition of $\cM_{\cP}$. Though subtle, this choice of $P$ ensures that the loop considered below avoids the self-intersection locus which is where the monodromy could otherwise permute the tangent spaces of local branches (see \cite[Remark 7.8]{MirWri2}, \cite{EMM}).
    
    Since the self-intersection locus is $GL_2(\mathbb{R})$-invariant, the $GL_2(\mathbb{R})$-orbit of $U(P)$ lies outside the self-intersection locus. The path $(X,e^{i\phi}\omega)$ for $\phi\in[0,2\pi/k]$ lies in $\mathcal M_{\mathcal P}$ and defines a loop in the stratum since $\tau^*\omega=\zeta\omega$. Since the tangent bundle of an affine invariant subvariety is flat, it is invariant under parallel transport. The monodromy of this loop is induced by $\tau$, so $T_{U(P)}\cM_{\cP}$ is $\tau^*$-invariant.
\end{proof}
We will use these sublemmas to now show that $S = V$, which means that $T_{U(P)}\cM_{\cP}$ contains $E_\zeta$ on the level of absolute cohomology. To prove this equality, we will show that $S$ is symplectic and that $S$ contains a coisotropic subspace. This will allow us to quickly deduce that $S^{\perp_V} = 0$ via a series of inclusions. We then deduce that $S = V$ since $V = S \oplus S^{\perp_V}$ by the symplectic orthogonal decomposition.
\begin{sublem}\label{sublem:coisotropic}
$S=V$.
\end{sublem}

\begin{proof}

Because $p(T_{U(P)}\cM_{\cP})$ is symplectic and $\tau^*$-invariant, its
decomposition into sums of conjugate eigenspaces is orthogonal by the argument in Sublemma \ref{sl:sympl}. Consequently, $S$ is symplectic. 

Because $T_{U(P)}\cM_{\cP}$ is defined over $\mathbb{R}$ and contains $W$ by Lemma \ref{lem:local}, it contains $\overline W$ as well. Since $p$ is surjective and $\tau^*$-equivariant, $p:E_\zeta \to E^{\mathrm{abs}}_\zeta$ is surjective. Since the
conditions on $W$ are on the level of absolute cohomology, it follows that $$p(W+\overline W)=V\cap\Ann(A)\subseteq S.$$ 

Let $\text{PD}(A_{\mathbb{C}}) \subseteq H^1(X;\mathbb{C})$ denote the Poincar\'e dual of the complexification of $A$. By
Lemma \ref{lem:isotropic}, $\text{PD}(A_{\mathbb{C}})$ is isotropic and $\tau^*$-invariant. In particular, $\tau^*$-invariance implies that $\text{PD}(A_{\mathbb{C}})$ decomposes into its intersections with the eigenspaces of $\tau^*$ in $H^1(X;\mathbb{C})$. It follows that the projection
of $\text{PD}(A_{\mathbb{C}})$ onto $V$ is just $\text{PD}(A_{\mathbb{C}})\cap V$. We obtain $p(W+\overline W)=(\text{PD}(A_{\mathbb{C}})\cap V)^{\perp_V}.$
Because $\text{PD}(A_{\mathbb{C}})\cap V$ is isotropic, $p(W+\overline W)$ is coisotropic. 

We have that $S^{\perp_V}\subseteq p(W+\overline W)^{\perp_V}\subseteq p(W+\overline W)\subseteq S.$ In particular, the first, and obviously third, inclusion follows from $p(W+\overline W) \subseteq S$ which we showed above. The second follows from $p(W+\overline W)$ being coisotropic.

Since $S$ is symplectic and $S \subseteq V$, $S\cap S^{\perp_V}=0$. Thus
$S^{\perp_V}=0$ which implies $S=V$.
\end{proof}

Since $T_{U(P)}\mathcal M_{\cP}$ is $\tau^*$-invariant and $p$ is $\tau^*$-equivariant, we have that
$p(T_{U(P)}\mathcal M_{\mathcal P}\cap E_\zeta)
=E_\zeta^{\mathrm{abs}}.$ Moreover, since the constraints defining $W$ within $E_\zeta$ involve only absolute periods,
$$ \ker(p|_{E_\zeta})\subseteq W\subseteq T_{U(P)}\mathcal M_{\mathcal P}. $$
Since $ \ker(p|_{E_\zeta})\subseteq T_{U(P)}\mathcal M_{\mathcal P}$ and $E_\zeta^{\mathrm{abs}} \subseteq p(T_{U(P)}\cM_{\cP})$ by Sublemma \ref{sublem:coisotropic}, we are done. 
\end{proof}

\begin{proof}[Proof of Theorem \ref{T:Main1}]
Lebesgue almost every surface in the locus of holonomy covers of $\cC$ has $\cM_{\cC}$ as its orbit closure by Aygun \cite[Lemma 3.1]{Aygun2025_PrimeOrderkDifferentials}. Because $E_\zeta \subseteq T\cM_{\cP}$ by Proposition \ref{prop:completion}, $\cM_{\cP}$ contains an open subset of the locus of holonomy covers of $\cC$ and the previous statement implies $\cM_{\cP} = \cM_{\cC}$. By Apisa-Aygun \cite[Theorem 1.2]{apisa2026componentsstratakdifferentialsorbit}, when $\cC$ is nonhyperelliptic, $\cM_{\cC}$ is a component of a stratum when $k$ is odd or a full locus of holonomy covers of quadratic differentials when $k$ is even. 

We conclude this proof by showing that $\cC$ is nonhyperelliptic. The outer boundary component and every hole of $P$ before adding in the barriers has at least three vertices. Each added free barrier contributes two vertices, and each added attached barrier contributes three vertices. Thus the number of singularities $n$ on $D(P)$ is
$$n = m + 2b + 3a \geq 3(h+1) + 2b + 3a \geq 5$$
since $h+b > 0$ and every vertex gives a nonzero singularity on $D(P)$ in $\cC$. On the other hand, a hyperelliptic component has at most four singularities by Chen-Gendron \cite{ChenGendron}, so $\cC$ is nonhyperelliptic. 
\end{proof}

\section{Counting periodic billiard trajectories} \label{S:counting}

In this section, we will prove Theorem \ref{T:Main2} using Theorem \ref{T:Main1}. The first step is to determine the orbit closures of unfoldings of generic elements in $\cP$.

\begin{lem} \label{lem:almostevery}
    For Lebesgue almost every $P\in \cP$, the orbit closure of $U(P)$ is $\cM_{\cP}$.
\end{lem}
\begin{proof}
    Recall that there are only countably many proper affine invariant subvarieties contained in $\cM_{\cP}$ by Eskin-Mirzakhani-Mohammadi \cite{EMM}. Since $U(\cP)$ in period coordinates is locally an open subset of a real linear subspace, these countably many proper subvarieties in $\cM_{\cP}$ intersect $U(\cP)$ at a measure zero subset (with respect to Lebesgue measure on $U(\cP)$) or $U(\mathcal P)$ lies in one of these proper affine invariant subvarieties. If it were the latter, $\cM_{\cP}$ is not the smallest affine invariant subvariety containing $U(\cP)$ which is a contradiction. Therefore, the $GL_2(\mathbb{R})$-orbit closure of any surface aside from a
measure zero set in $U(\cP)$ cannot be a proper subvariety in $\cM_{\cP}$ and thus is $\cM_{\cP}$.
\end{proof}

We prove Theorem \ref{T:Main2} by first computing the asymptotics of functions counting cylinders on the doubles. We then use Lemma \ref{lem:finiteinvariant} to get the asymptotic relationship between the number of cylinders of length $L$ on $D(P)$ and the number of bands of length $L$ on $P$ for all $P \in \cP$.  

Since $P$ is obtained from $D(P)$ by quotienting by an involution, a band on $P$ lifts to at most two cylinders on $D(P)$. Some bands unfold into two cylinders on $D(P)$, while others may unfold into just one cylinder. The latter happens for only finitely many bands. Lemma \ref{lem:finiteinvariant} is an equivalent way to formalize this, and its proof is essentially the proof of the first statement of Apisa \cite[Lemma 8.6]{Apisa-Codim1Hyp} which treats the case where there are no holes or barriers. Note that cylinders on $D(P)$ may self-intersect when $k>2$.

\begin{lem} \label{lem:finiteinvariant}
Let $P$ be a rational polygon with holes and barriers and let 
$\iota:D(P)\to D(P)$ be the reflection involution exchanging 
the two copies of $P$. Then there are only finitely many 
$\iota$-invariant cylinders on $D(P)$.
\end{lem}
\begin{proof}
Let $C$ be an $\iota$-invariant cylinder on $D(P)$. Choose a lift 
$\widehat{C}$ of $C$ to $U(P)$ and denote its direction 
by $\theta$. Since $\iota$ lifts to $\sigma$ and $\iota(C)=C$, 
there exists $j\in\mathbb{Z}$ such that $\sigma(\widehat{C})=\tau^j(\widehat{C}).$
Since $\sigma$ acts by horizontal reflection and $\tau$ 
acts by rotation by $2\pi/k$, we obtain $
-\theta\equiv\theta+\frac{2\pi j}{k}\mod{\pi}.$
Consequently, $\theta\in\frac{\pi}{2k}\mathbb{Z}
\mod{\pi}$. Thus, the lifts of $\iota$-invariant cylinders 
on $D(P)$ point in finitely many directions on $U(P)$. 
Since there are only finitely many cylinders 
in any given direction on $U(P)$, the claim follows.
\end{proof}

\begin{proof}[Proof of Theorem \ref{T:Main2}] By Theorem \ref{T:Main1}, $\cM_{\cP}$ is a full component of a stratum of translation surfaces when $k$ is odd or a full locus of holonomy covers of quadratic differentials when $k$ is even. Almost every $P \in \cP$ unfolds into a surface whose orbit closure is $\cM_{\cP}$ by Lemma \ref{lem:almostevery}. For such $P$, Eskin-Mirzakhani-Mohammadi \cite{EMM} give us the following weak asymptotic, which has recently been promoted to exact asymptotic by Solan \cite{Sol26} and Zhang \cite{Zha26}, $$
\#\left\{
\substack{
\text{cylinders on }  U(P)\\
\text{ of length } < L
}
\right\}
\sim
\frac{\hat{c}\cdot\pi L^2}
{\operatorname{Area}(U(P))}
$$
where $\hat{c}$ is the Siegel-Veech constant associated to the component of the stratum containing $U(P)$ when $k$ is odd or the locus of holonomy covers of quadratic differentials containing $U(P)$ when $k$ is even.
   
Away from singularities, $\pi: U(P) \to D(P)$ is a Riemannian cover. Since a cylinder core curve on $D(P)$ has trivial linear holonomy, it has $k$ lifts to $U(P)$. Furthermore, since we mark the preimages of all vertices, we cannot isotope one lift to another. Since $\pi$ is a local isometry away from singularities, cylinders on $D(P)$ lift to cylinders of the same length, and cylinders on $U(P)$ project to cylinders of the same length. It follows there is a $k$-to-$1$ correspondence between cylinders of length $L$ on $U(P)$ and on $D(P)$. Moreover, $\text{Area}(U(P)) = k \cdot\text{Area}(D(P))$. Therefore, $$
\#\left\{
\substack{
\text{cylinders on }  D(P)\\
 \text{ of length } < L
}
\right\}
\sim
\frac{\hat{c}\cdot\pi L^2}
{k^2\cdot\operatorname{Area}(D(P))}.
$$

Lastly, Lemma \ref{lem:finiteinvariant} implies that, other than finitely many exceptions, a band lifts to two cylinders. Each of these two cylinders has the same length as the band it projects to since the quotient map $D(P) \to P$ is a local isometry away from the boundary and each lifted trajectory closes after one period of the billiard trajectory. The finitely many bands which lift to a unique cylinder on $D(P)$ do not affect the asymptotics, so we disregard them. 

Since we, up to finitely many exceptions, have a $2$-to-$1$ correspondence between cylinders of length $L$ on $D(P)$ and bands of length $L$ on $P$ and $\text{Area}(D(P)) = 2\text{Area}(P)$, we obtain that $$N_P(L)
\sim
\frac{\hat{c}\cdot\pi L^2}
{4k^2\cdot\operatorname{Area}(P)}.
$$
\end{proof}
\subsection{Examples} In this subsection, we work through two examples of computing the asymptotic using Theorem \ref{T:Main2}. In Example \ref{ex1}, $k$ is even, so the cylinder Siegel-Veech constant is computed from its canonical intermediate $(k/2)$-cyclic branched cover. In Example \ref{ex2}, $k$ is odd, so the cylinder Siegel-Veech constant is computed from the connected stratum containing its unfolding. 

\begin{ex} \label{ex1}
Let $\mathcal{P}$ be the family of right isosceles
triangles with a rectangular hole whose sides are
parallel to the legs of the triangle. See Figure \ref{fig:example}.
\begin{figure}[ht]
\centering
\begin{tikzpicture}[scale=1]
    % Outer boundary and rectangular hole
    \fill[gray!20,even odd rule]
        (0,4) -- (0,0) -- (4,0) -- cycle
        (0.8,1.8) rectangle (2.0,0.8);

    % Outer boundary
    \draw[thick,red]
        (0,4) -- (0,0) -- (4,0) -- cycle;

    % Rectangular hole
    \draw[thick,blue]
        (0.8,1.8) rectangle (2.0,0.8);

    % Angle arcs
    \draw (0,3.35)
        arc[start angle=-90,end angle=-45,radius=0.65];
    \draw (3.35,0)
        arc[start angle=180,end angle=135,radius=0.65];

    % Angle labels
    \node at (0.43,2.95) {$\pi/4$};
    \node at (2.95,0.43) {$\pi/4$};

    % Polygon label
    \node at (2.45,0.95) {$P$};
\end{tikzpicture}
\caption{}
\label{fig:example}
\end{figure}
In this case,
$h=1$, $k=4$, and the list of angles in $P$ is $\left(
\left(\frac{\pi}{4}\right)^2,
\frac{\pi}{2},
\left(\frac{3\pi}{2}\right)^4
\right).$
Hence, the locus of doubles $D(\cP)$ lives in the stratum $\Omega^4\mathcal{M}_1(2^4,-2,-3^2).$ Its canonical intermediate double cover is branched precisely over the two
poles of order $-3$ and thus lives in the stratum $\mathcal{Q}=\Omega^2\mathcal{M}_2(1^8,-1^4)$ by the Riemann-Hurwitz formula (see \cite[Section 5]{ChenGendron}). 
By \cite[Table C.2]{ABCDGLW23}, the area
Siegel-Veech constant associated to $\mathcal{Q}$ is
$$
c_{\mathrm{area}}(\mathcal{Q})
=\frac{688823}{303270\pi^2}.
$$
Since $\dim_{\mathbb{C}}\mathcal{Q}=14$, it follows
from \cite[Equation (4)]{Gouj} that the cylinder Siegel-Veech constant for $\cQ$ is
$$
c_{\text{cyl}}(\mathcal{Q})
=13c_{\mathrm{area}}(\mathcal{Q})
=\frac{8954699}{303270\pi^2}.
$$
Passing to the locus of holonomy covers of $\cQ$,
with the preimages of the simple poles marked, we
obtain $\hat{c}=2 \cdot 2c_{\mathrm{cyl}}(\mathcal{Q})$. In particular, one factor of $2$ comes from the area normalization of the Siegel-Veech constant since the area of the holonomy cover is twice the area of the quadratic differential. The other factor of $2$ is because a cylinder on the quadratic differential always lifts to two cylinders of the same length since we mark the preimages of the simple poles.
Therefore, by Theorem \ref{T:Main2} for almost every
$P\in\mathcal{P}$,
$$ N_P(L)
\sim
\frac{8954699}{4852320\pi}
\frac{L^2}{\operatorname{Area}(P)}.
$$
\end{ex}
\begin{ex}\label{ex2}
Let $\mathcal P$ be the family of equilateral triangles with an equilateral triangular hole whose sides are parallel to the corresponding sides of the outer triangle. Attach a barrier to the interior of the base of the outer
triangle which is parallel to its left side. See Figure \ref{F:Ex2}.

\begin{figure}[ht]
\centering
\begin{tikzpicture}[line join=round]
  \coordinate (A) at (0,0);
  \coordinate (B) at (6,0);
  \coordinate (C) at (60:6);
  \coordinate (D) at (2.42,1.18);
  \coordinate (E) at ([shift={(0:1.55)}]D);
  \coordinate (F) at ([shift={(60:1.55)}]D);
  \coordinate (S) at (1.05,0);
  \coordinate (T) at ([shift={(60:1.85)}]S);

  % Shaded polygon
  \fill[even odd rule,fill=black!9]
    (A)--(B)--(C)--cycle
    (D)--(E)--(F)--cycle;

  % Outer boundary
  \draw[thick,red]
    (A)--(B)--(C)--cycle;

  % Triangular hole
  \draw[thick,blue]
    (D)--(E)--(F)--cycle;

  % Attached barrier
  \draw[very thick,black] (S)--(T);

  % Angle arcs
  \draw (S) ++(0:.32) arc (0:60:.32);
  \draw (S) ++(60:.32) arc (60:180:.32);

  % Angle labels
  \node at (.90,.72) {$\frac{2\pi}{3}$};
  \node at (1.70,.38) {$\frac{\pi}{3}$};

  % Polygon label
  \node at (3,3.63) {$P$};
\end{tikzpicture}
\caption{}
\label{F:Ex2}
\end{figure}
In this case, $h=a=1$, $b=0$, and $n=9$. The three edge directions differ by multiples of $\pi/3$, so $k=3$. The angles at the two sides of the attachment are $\pi/3$ and $2\pi/3$, and the interior endpoint has angle $2\pi$. Thus, the list of angles on $P$ is $ \left((\pi/3)^4,\,2\pi/3,\,(5\pi/3)^3,\,2\pi\right)$ and the locus of doubles $D(\cP)$ lives in the stratum $\Omega^3\mathcal M_1(2^3,3,-1,-2^4)$. See Figures \ref{fig:doubles} (B) and \ref{fig:holonomycover} for $D(P)$ and $U(P)$ respectively.

The degree three holonomy cover is ramified over the eight singularities of orders $2,-1,-2$ and unramified over the zero of order $3$. In particular, the Riemann-Hurwitz formula (Proposition \ref{P:RH}) gives that $U(P)\in\Omega^1\mathcal M_9(4^3,1^4,0^4)$ which is a connected stratum. Since $k$ is odd, Theorem \ref{T:Main1} gives that $\mathcal M_{\mathcal P}=\Omega^1\mathcal M_9(4^3,1^4,0^4)$. 

Chen-M\"oller-Sauvaget-Zagier \cite{MR4145791} prove that the area Siegel-Veech constant for connected strata $\Omega^1\cM_g(\mu)$ can be described in terms of intersection numbers on the incidence variety compactification, $a(\mu)$ and $d(\mu)$. These constants are rigorously defined in \cite[Equations (12) and (99)]{MR4145791}. Using\footnote{The Python code used to compute these intersection numbers via the formulas from \cite{MR4145791} can be found here
\url{https://github.com/jaaygun-cell/CMSZ-intersection-numbers}.} the formulas in \cite[Theorem 3.1 and Proposition 10.1]{MR4145791}, for $\mu=(4^3,1^4)$,
$$
 a(\mu)=-\frac{4307184831190207}{963158999040},
 \qquad d(\mu)=\frac{1576616324758294807}{18728091648000}.
$$
Marking regular points preserves the area Siegel-Veech constants since the areas of the resulting smaller cylinders sum to the area of the original cylinder. Hence, by \cite[Equation (100)]{MR4145791},
$$
 c_{\mathrm{area}}(\Omega^1\mathcal M_9(4^3,1^4,0^4)) =  c_{\mathrm{area}}(\Omega^1\mathcal M_9(4^3,1^4))
 =-\frac{d(\mu)}{4\pi^2a(\mu)}
 =\frac{14189546922824653263}{3015029381833144900\,\pi^2}.
$$

By Vorobets \cite[Theorem 1.6(b)]{Voro2005}, the cylinder Siegel-Veech constant for $\Omega^1\cM_9(4^3,1^4)$ is
$$ c_{\text{cyl}}(\Omega^1\cM_9(4^3,1^4)) =(2\cdot 9+7-2)c_{\mathrm{area}}(\Omega^1\mathcal M_9(4^3,1^4,0^4)) = 23c_{\mathrm{area}}(\Omega^1\mathcal M_9(4^3,1^4,0^4)).$$ Adding in a marked point splits each cylinder containing it into two of the same circumference. On a unit area surface, the probability that a marked point lies in a given cylinder equals the area of the cylinder. Each of the four marked points therefore adds $c_{\mathrm{area}}(\Omega^1\mathcal M_9(4^3,1^4,0^4))$ to
the cylinder Siegel-Veech constant by Vorobets \cite[Theorem 1.7]{Voro2005}. Hence,
$$
 \hat c=(23+4)c_{\mathrm{area}}(\Omega^1\mathcal M_9(4^3,1^4,0^4))
 =\frac{383117766916265638101}{3015029381833144900\,\pi^2}.
$$
By Theorem \ref{T:Main2}, for almost every $P\in\mathcal P$,
$$
 N_P(L)\sim
 \frac{42568640768473959789}{12060117527332579600\,\pi}
 \frac{L^2}{\operatorname{Area}(P)}.
$$
\end{ex}
\bibliography{references}{}
\bibliographystyle{amsalpha.bst}

\end{document}